\documentclass[11pt]{article}
\usepackage{amsmath}    
\usepackage{longtable}  
\usepackage{latexsym}	
\usepackage{amssymb}	
\usepackage{epsfig}
\usepackage{algorithmic}

\usepackage[title]{appendix}

\newtheorem{definition}{Definition}[section]
\newtheorem{algorithm}{Algorithm}[section]

\newtheorem{theorem}{Theorem}[section]
\newtheorem{lemma}{Lemma}[section]

\newtheorem{corollary}{Corollary}[section]
\newtheorem{remark}{Remark}[section]

\newcommand{\qed}{\nobreak \ifvmode \relax \else \ifdim\lastskip<1.5em \hskip-\lastskip \hskip1.5em plus0em minus0.5em \fi \nobreak \vrule height0.75em width0.5em depth0.25em\fi} 

\newenvironment{proof}[1][Proof:]{\begin{trivlist} 
		\item[\hskip \labelsep {\bfseries #1}]}{\end{trivlist}}

\def\0{\bf \0}

\def\M{{\bf M}}

\def\0{{\bf 0}}

\def\R{\mathbb{R}}
\def\S{{\bf S}}
\def\T{{\bf T}}

\def\T{{\rm T}}
\def\dist{{\rm dist}}
\def\inf{{\rm inf}}

\def\grad{{\rm grad}}
\def\Hess{{\rm Hess}}
\def\Exp{{\rm Exp}}
\def\trace{{\rm trace}}

\begin{document}

\title{A robust Riemannian BFGS algorithm for minimizing the discrete logarithmic energy function}
\author{Y. Yang
\footnote{Goddard Space Flight Center, NASA, 8800 Greenbelt Road, Greenbelt, MD 20771, USA. Email: yaguang.yang@verizon.net. ORCID iD: 0000-0002-2943-9389}
 }
\date{}

\maketitle

\begin{abstract}
This paper proposes a robust Riemannian BFGS algorithm for minimizing the discrete logarithmic energy function discussed in Smale's 7th problems. The algorithm is proved to converge to at least a local minimizer. Under an assumption that the accumulated error between the iterates and the local minimizer is finite, the algorithm is proved to converge in superlinear rate. Finally a conservative iterative complexity bound is provided for a special case of the algorithm.
\newline
{\bf MCS:} 58C05, 65K05, 65Y20, 90C26, 90C53.
\end{abstract}

\section{Introduction}

Let $\S^{2}$ denote the unit sphere embedded in $\mathbb{R}^{3}$. Let ${x}_{1},{x}_{2},\ldots,{x}_{N}\in \S^{2}$ be $N$ points on the sphere, and define
\[
{x}=({x}_{1},{x}_{2},\ldots,{x}_{N})
\in (\S^{2})^{N}.
\]
Smale's seventh problem concerns the existence of an algorithm for finding a near-optimal configuration of points that minimizes the logarithmic energy. This problem can be formulated as a nonlinear constrained optimization problem:
\begin{eqnarray}
\min_{x} \quad
f_{N}({x})
&=&
\sum_{1\le i<j\le N}
\log \frac{1}{\|{x}_{i}-{x}_{j}\|}
=
-\sum_{1\le i<j\le N}
\log \|{x}_{i}-{x}_{j}\|
\nonumber\\
\text{s.t.} \quad
&&
\mathbf{x}\in (\S^{2})^{N}
\label{smale7P}
\end{eqnarray}
where $f_N(x)=-\sum_{1\le i<j\le N}\log \|{x}_{i}-{x}_{j}\|$ is called discrete logarithmic energy function or simply logarithmic energy function. Let ${x}^{*}$ denote a global minimizer of \eqref{smale7P}, and let $f_{N}({x}^{*})$ be the corresponding optimal value. Smale's seventh problem asks whether there exists an algorithm whose computational complexity is bounded by a polynomial in $N$ and that produces a configuration $\hat{x}$ satisfying
\begin{equation}
f_{N}(\hat{x}) - f_{N}({x}^{*}) \le c\log N,
\label{bound}
\end{equation}
where $c$ is a universal constant independent of $N$. The origins of this problem can be traced back to 1904 Thomson's study of the equilibrium distribution of electrons on a sphere \cite{thomson1904}. Despite substantial progress over the past century, Smale's seventh problem remains open.

Equivalently,  Smale's seventh problem can be formulated as an optimization problem on the Riemannian manifold $(\S^{2})^{N}$ as follows:
\begin{equation}
\min_{x \in (\S^{2})^{N}} 
-\sum_{1\le i<j\le N}
\log \|{x}_{i}-{x}_{j}\|
\label{smale7R}
\end{equation}

Considering a nonlinear constrained optimization problem as an optimization problem on a Riemannian manifold was first proposed by Michel Gabay in 1982 \cite{gabay82}. However, the problem was first treated rigorously by Steven T. Smith in his Ph.D. thesis \cite{smith93} in 1993. Smith proposed several algorithms and established their convergence under the assumption that the global minimizer of the one-dimensional search subproblem can be attained exactly. This assumption was relaxed for steepest descent and Newton algorithms in 1996 in a PhD thesis \cite{yang96} by replacing the exact one-dimensional search with a generalized Armijo search strategy, and global convergence of the resulting algorithms was established. These results were published 11 years later in \cite{yang07}.

The perspective of viewing optimization problems on Riemannian manifolds is particularly powerful because it provides a unified framework for both constrained and unconstrained optimization; indeed, the entire Euclidean space can be regarded as a special Riemannian manifold. This means that many efficient and effective algorithms for unconstrained optimizaion may be extended to smooth equality constrained optimization. However, optimization on a general manifold can be challenging because it relies on the exponential map or retraction, which maps a tangent vector at a point $p$ on the manifold to the corresponding geodesic passing through $p$. For general manifolds, computing the exponential map (retraction) can be difficult or even intractable. Fortunately, Alan Edelman and his coauthors demonstrated in their influential work \cite{eas98} that a broad class of orthogonal matrix manifolds admits explicit analytical expressions for the exponential map. Since then, many practical optimization algorithms have been developed for such manifolds. The first monograph by Absil and his coauthors devoted to optimization on Riemannian manifolds was published in 2007 \cite{ams09}, helping to stimulate extensive research activity in this area.

It is worthwhile to note that Smale's seventh problem published in 1998 \cite{smale98} is closely related to the robust pole assignment problem studied in \cite{yang96}. Specifically, the former can be formulated as an optimization problem on the manifold $\M=\underbrace{ S^{2 } \times \cdots \times (\S^{2})}_{N \text{copies of }S^{N-1}},$ whereas the latter is an optimization problem on $\underbrace{S^{N-1} \times \cdots \times S^{N-1}}_{N \text{copies of }S^{N-1}}.$ Although it was recognized that the robust pole assignment problem admits explicit analytical expressions for the exponential map and an optimization algorithm was proposed  in \cite{yang96}, people in optimization community remained unaware of Smale's seventh problem until recently. Furthermore, there appears to have been limited interaction between the communities studying Smale's seventh problem and those working on optimization on Riemannian manifolds. As a consequence, the close relationship between these two lines of research seems not to have been recognized.

One class of the most attractive optimization algorithms on Riemannian manifold are likely the BFGS algorithms on Riemannian manifold \cite{gabay82,hga15,rw12,yhag16} because BFGS is one of the most successful algorithms for unconstrained optimization problem. For unconstrained optimization problems in $\mathbb{R}^n$, it is well known that the classical BFGS algorithm may fail to converge when the objective function is nonconvex \cite{dai02}. Consequently, various modified BFGS algorithms have been proposed. One of the earliest and most widely known modifications is due to \cite{lf01a}, followed by numerous subsequent developments, including \cite{lf01b,ps24,wlq06,yang24} and the references therein. Among these methods, the robust BFGS algorithm proposed in \cite{yang24} is globally convergent, achieves a superlinear convergence rate, and demonstrates computational efficiency and effectiveness through extensive numerical experiments involving more test problems than the other methods considered so far. Motivated by these properties, we extend the approach of \cite{yang24} to develop a BFGS algorithm on Riemannian manifolds and apply it to solve Problem~(\ref{smale7R}). Although we have relaxed our objective to finding a local minimizer, existing BFGS algorithms on Riemannian manifold for general nonconvex problems, such as \cite{rw12,hag18}, still require certain assumptions to establish convergence result. In this paper, we verify that these assumptions hold for the discrete logarithmic energy function. Namely, we show (a) the discrete logarithmic energy function is locally, geodetically, and strictly convex on Riemannian manifold, this implies that all local minimizers are isolated, (b) the discrete logarithmic energy function, its gradient and Hessian are all locally Lipschitz continuous on Riemannian manifold. As a result, we establish the global convergence of the robust BFGS algorithm on Riemannian manifold for the discrete logarithmic energy function without any assumptioin. To establish the local convergence rate, we made only one assumption that is discussed in Section~\ref{superlinear}.

In the remainder of the paper, we use $f$ for any smooth function and $f_N$ specifically for the discrete logarithmic energy function defined in \eqref{smale7P}. For vectors and matrices, we use the superscript $x^k$ and $E^k$, respectivey, to denote their values at iteration $k$. For a scalar quantity, we use the subscript $\alpha_k$ to denote its value at iteration $k$, while the superscript $\alpha^a$ denotes its $a$-th power.

\section{Preliminary}

Our notations follow from \cite{boumal23,smith93}. Let $\left\| \cdot\right\|$ denote the Euclidean norm of its argument, and ${\bf M}$ denote a smooth manifold embedded in $n$-dimensional Euclidean space $\R^n$. Let $c(t): [t_0, t_1] \rightarrow {\bf M}$ denote a smooth curve segment on ${\bf M}$, where $c(t)=(x_1(t),\ldots,x_n(t)) \in \M \subset \R^n$. Let the {\it tangent vector} to a curve $c(t)$ on ${\bf M}$ at $p=c(t_0)$ be the derivation $X=c'(t_0): f \in {\cal F}({\bf M}) \rightarrow \R$ defined by
\begin{equation}
Xf=\frac{d(f \circ c(t))}{dt} \bigg|_{t_0}, \nonumber
\end{equation}
where ${\cal F}({\bf M})$ denotes the set of all real valued smooth functions on ${\bf M}$, and $\R$ denotes one-dimensional Euclidean space. Therefore, the tangent vector at $p=c(t_0)$ is the derivation determined by the curve $c(t)$ and records the first-order behavior of curves through $p$. 

Let $c_{p}$ be the collection of all curves $c(t)$ on ${\bf M}$ through $p=c(t_0)$. The set of all tangent vectors arising from curves in $c_{p}$ is denoted by ${\cal T}_{p}({\bf M})$ and is called the {\it tangent space at $p$}. We then denote by ${\bf V}$ the vector field on a curve $c$ that assigns to each point $p \in c (t)$ a tangent vector $V_p$ to $c(t)$ at $p$, by ${\cal X}({\bf M})$ all smooth vector fields on ${\bf M}$. Let $U$ and $V$ be any two tangent vectors on ${\cal T}_{p}({\bf M})$. A Riemannian metric is a smoothly varying inner product $g_p:  {\cal T}_{p}({\bf M}) \times {\cal T}_{p}({\bf M}) \rightarrow \R$, i.e., $ g_p(U,V) = \left\langle U,V  \right\rangle$. In local coordinates, $g_p(U, V) = \sum_{i,j=1}^m g_{ij}(p) U^iV^j$ where $m$ is the dememsion of ${\cal T}_{p}({\bf M})$, and  $g_{ij}(p)$ is a positive definite matrix whose entries depend smoothly on $p$. A special case $g_{ij}=\delta_{ij}$ at each point $p$ corresponds locally to the Euclidean metric. A smooth manifold equipped with a Riemannian metric is called a Riemannian manifold.

For all $X$, $Y$, $W$, $V \in {\cal X}({\bf M})$, $a$, $b \in \R$, and $f$, $g \in {\cal F}({\bf M})$, let $aX$, $bY$ be the multiplications of a constant and a vector field, let $fX$, $gY$ be the multiplications of a real valued smooth function and a vector field. We define a {\it connection} or the {\it covariant} derivative by $\nabla$ on ${\bf M}$ as a function $\nabla : {\cal X}({\bf M}) \times {\cal X}({\bf M}) \rightarrow {\cal X}({\bf M})$ such that
\begin{description}
\item [(C 1)] $\nabla_VW$ is ${\cal F}({\bf M})$-linear in $V$; i.e.,
$\nabla_{fX+gY}W=f \nabla_XW+g \nabla_YW$;
\item [(C 2)] $\nabla_VW$ is $\R$--linear in $W$; i.e.,
$\nabla_V(aX+bY)=a\nabla_VX+b \nabla_VY$;
\item [(C 3)] $\nabla_V(fW)=(Vf)W+f\nabla_VW$.
\end{description}
For our purpose, $\nabla$ will denote the {\it Levi-Civita connection}, i.e., the unique connection satisfying (C4) and (C5). 
\begin{description}
\item [(C 4)] $[V, W]=\nabla_VW-\nabla_WV$
\item [(C 5)] $X \left\langle V, W \right\rangle = \left\langle \nabla_XV, W \right\rangle
+ \left\langle V, \,\,  \nabla_XW \right\rangle$
\end{description}
for all $X$, $V$, $W \in {\cal X}({\bf M})$. Let ${\cal D}_p$ be the set of vectors $V \in {\cal T}_p({\bf M})$ such that the maximal geodesic $c_V(t)$ satisfying $c_V(0)=p$ and $c_V'(0)=V$ is defined at least on $[0,1]$. The {\it exponential map} of ${\bf M}$ at $p$ is a function defined by
\[ {\Exp}_p: {\cal D}_p \rightarrow {\bf M}  \]
such that ${\Exp}_p(V)=c_V(1)$ for all $V \in {\cal D}_p$.

Fix a vector $V \in {\cal T}_p({\bf M})$, and let $t \in \R$, then the geodesic $s \rightarrow c_V(ts)$ has initial velocity $tc'_V(0)=tV$. Since both curves are geodesics with the same initial point and initial velocity $tV$, uniqueness implies that $c_{tV}(s)=c_V(ts)$ whenever both sides are defined. In particular, if $V \in {\cal D}_p$, then 
\begin{equation}
{\Exp}_p(tV)=c_{tV}(1)= c_V(t). \nonumber
\end{equation}
Thus the exponential map carries a straight line on ${\cal T}_p({\bf M})$ to a geodesic of ${\bf M}$ through $p$. This map is also a diffeomorphism from a star-shaped neighborhood of $0 \in {\cal T}_p({\bf M})$ onto a so-called normal neighborhood $N_p$ of $p$ in ${\bf M}$ (\cite[p.339]{boothby86}). For $c(t) \in {\bf M}$ with $c(0)=p$, $c(1)=q$, the parallelism along $c(t)$ induces an isomorphism $P_{p\rightarrow q}: \,\, {\cal T}_p({\bf M}) \rightarrow {\cal T}_q({\bf M})$ defined by $P_{p\rightarrow q}(Y(0))=Y(c)$, where $Y(t) \in {\cal T}_{c(t)}({\bf M})$ with $Y(0)$ a vector in ${\cal T}_{c(0)}({\bf M})$. Similarly, we define the vector field $\tilde{X}$ on $N_p$ adapted to the tangent vector $X$ in ${\cal T}_p$ by $\tilde{X}_q= P_{p\rightarrow q}X$, the {\it parallel transport} of X along geodesic joining $p$ and $q$ within a normal neighborhood. It is known that parallel transport is a linear isometry (\cite[p.66]{oneill83}). To illustrate the rate of change of a function on a manifold ${\bf M}$, we denote by $({\grad} f)(p)$ the gradient of $f \in {\cal F}({\bf M})$ on ${\bf M}$ at $p$ that satisfies 
\[
df_p(X) := \left\langle ({\rm grad} f)(p), X \right\rangle =Xf
\]
for all $X \in {\cal T}_p({\bf M})$. To analyze the convergence property, we need to introduce Hession on Riemannian manifold. The Riemannian Hessian of $f \in \mathcal{F}(\M)$ at $x \in \M$ is the linear map $\Hess f(x): \mathcal{T}_x(\M) \rightarrow  \mathcal{T}_x(\M)$ defined as follows:
\begin{equation}
\Hess f(x)[u] = \nabla_u \grad f.
\label{hessian}
\end{equation} 
Equivalently, $\Hess f$ maps $\mathcal{X}(\M)$ to $\mathcal{X}(\M)$ because of the right-hand side of (\ref{hessian}). 

As we consider only Smale's $7$-th problem, we will focus on the manifold defined on $(\S^2)^N$, it is well-known that the geodesics on sphere are great circles and parallel transport along a geodesic is equivalent to rotating the tangent plane along the corresponding great circle. The tangent plane of the sphere at $x$ is defined by
\begin{equation}
{\cal T}_{x}(\S^{2})=\{ v \in \R^3 : x^T v =0 \}. \nonumber
\end{equation} 
Let $x \in \S^{2}$, $c'(t)=h \in {\cal T}_{x}(\S^{2})$ be a tangent vector at $x$, and $v \in {\cal T}_{x}(\S^{2})$ be any tangent vector. Then, the geodesic emanating from $x$ in the direction of $h$ is given by
\begin{equation}
{\Exp}_{x}(th)=x\cos(\| h \| t) + \frac{h}{\| h \|} \sin( \| h \| t)=x(t):=R_x(th) \in \S^2,
\label{expMap}
\end{equation} 
the parallel transport of $h$ along this geodesic is given by
\begin{equation}
P_{x \rightarrow x_t}(h)=h\cos(\| h \|t) - x \| h \| \sin(\| h \| t):=h(t)=\dot{x}(t) \in \mathcal{T}_{x_t}(\S^2),
\label{parallelTG}
\end{equation} 
and the parallel transport of $v \in \mathcal{T}_{x_t}(\S^2)$ along this geodesic is given by
\begin{equation}
P_{x \rightarrow x_t}(v)[h]=v -(h^Tv)\left(\frac{x}{ \| h \|} \sin(\| h \|t) +\frac{h}{\| h \|^2} (1-\cos(\| h \|t) )\right):=v(t) \in \mathcal{T}_{x_t}(\S^2).
\label{parallelTr}
\end{equation} 
Taking $v=h$ reduces (\ref{parallelTr}) to (\ref{parallelTG}). It is straightforward to verify that $\| x(t) \|= \|x \|$, $\| h(t) \| = \| h \|$, and $\| v(t) = \|v \|$, i.e., the parallel transport does preserve the vector length represented in different tangent spaces, a fundamental property of the Levi-Civita connection. To extend BFGS from Euclidean space to Riemannian manifold, given $x(t)$, $h(t)$, and $v(t)$, it is desired to have inverse maps to get $x$, $h$, and $v$, which are provided as follows.
\begin{lemma}
Let $x \in \S^2$, $h \in \mathcal{T}_x(\S^2)$ be the unit length tangent vector, and $x(t)$ be the unique geodesic emanating from $x$ in the direction $h$. Let $v$ be any tangent vector on $\mathcal{T}_x(\S^2)$. Assume that the geodesic of $x(t)$ is given by (\ref{expMap}), the parallel transport of $h$ along this geodesic is given by (\ref{parallelTG}), and parallel transport of $v$ is given by (\ref{parallelTr}). The inverses of  (\ref{expMap}),  (\ref{parallelTG}), and  (\ref{parallelTr}) are given by
\begin{eqnarray}
x & = & x(t) \cos(\| h(t) \|t) - \frac{h(t)}{\| h(t) \|} \sin(\| h(t) \|t):=R_{x_t}^{-1}(th)=R_{x_t \rightarrow x}(th),
\label{expInv}
\end{eqnarray} 
\begin{eqnarray}
h & = &  x(t)\| h(t) \|\sin(\| h(t) \| t) + h(t) \cos(\| h \|t):=P_{x_t}^{-1}(h_t)=P_{x_t \rightarrow x}(h_t),
\label{geoInv}
\end{eqnarray} 
\begin{eqnarray}
v & = & v(t)+(h(t)^Tv(t))\left( \frac{x(t)}{ \| h(t) \|} \sin(\| h(t) \| t) - \frac{h(t)}{\| h(t) \|^2} (1-\cos(\| h(t) \|t) ) \right) \nonumber \\
& := & P_{x_t}^{-1}(v_t)[h_t]=P_{x_t \rightarrow x}(v_t)[h_t],
\label{parallelInv}
\end{eqnarray} 
where $P_{x_t}^{-1}(v_t)[h_t]=P_{x_t \rightarrow x}(v_t)[h_t]$ is a transport of $v_t \in \mathcal{T}_{x_t}(\S^2)$ along the geodesic defined by $h(t)$ to $v \in \mathcal{T}_{x}(\S^2)$. 
\end{lemma}
\begin{proof}
It is straightforward to verify these inverses. Equation (\ref{expInv}) is the unique geodesic emanating from $x(t)$ along $h(t)$ moving in $(-t)$ direction. Similar reasoning is used to derive (\ref{geoInv}) and (\ref{parallelInv}).
\hfill \qed
\end{proof}
It is straightforward to extend these results to $(\S^2)^N$.

For convex problem in $\R^n$, if we find a local minimizer, we actually find the unique global minimizer. In addition, the classical BFGS algorithm is globally convergent if an unconstrained problem in $\R^n$ is convex. Therefore, we would like to extend convexity to Riemannian manifold so that we may have similar claims. First, we define geodesic distance. Let $c: [a,b]  \rightarrow {\bf M}$ denote a curve on ${\bf M}$, $c'(t)$ its velocity, and $\| c'(t) \|$ its speed. The length of $c(t)$ from $c(a)$ to $c(b)$ is given by 
\begin{equation}
L(c)=\int_a^b  \| c'(t) \| dt. \nonumber
\end{equation} 
For $x$ and $y$ on ${\bf M}$, the Riemannian geodesic distance is defined as
\begin{equation}
\dist(x,y) = \inf_c L(c). \nonumber
\end{equation} 
For $x_i, x_j \in \S^2$, there is a simpler method to calculate the geodesic distance. In view of \eqref{expMap}, it follows that $x_j=x_k \cos(t)+h_k \sin(t)$ for some unit length $h_k \in \mathcal{T}_{x_k}(\S^{2})$, subsequently, $\dist(x_i,x_j) =\| x_k - x_k \cos(t)-h_k \sin(t) \|$.

The following definition extends convex set of $\R^n$ to the Riemannain manifold $\M$.
\begin{definition}
A subset $S$ of a Riemannian manifold $\M$ is {\it geodesically convex} if, for every $x,y \in S$, there exists a geodesic segment $c: [0,1] \rightarrow \M$ such that $c(0) = x$, $c(1) = y$ and $c(t)$ is in S for all $t  \in  [0,1]$.
\label{convexS}
\end{definition}

According to \cite[Definition 11.2]{boumal23}, any hemisphere of $(\S^{2})^{N}$ is geodesic convex subset.  Clearly, $(\S^2)$ and $(\S^2)^N$ is geodesically convex. For problem (\ref{smale7P}), it is straightforward to write the gradient and Hessian in $(\R^3)^N=\R^{3N}$ as follows:
\begin{equation}
\frac{d f_{N}(x)}{d x_k} =- \sum _{j \neq k}^{N} \left(\frac {(x_k-x_j)}{\|x_{k}-x_{j}\|^2} \right), \hspace{0.1in} k=1, \ldots,n
\label{smale7D}
\end{equation}
and 
\begin{eqnarray}
\frac{d^2 f_{N}(x)}{d x_k^2} & = & \sum _{j \neq k} \left(2\frac {(x_k-x_j)(x_k-x_j)^{T}}{\|x_{k}-x_{j}\|^4} -\frac {I_3}{\|x_{k}-x_{j}\|^2} \right) , \hspace{0.1in} k=1, \ldots,n. \nonumber
\end{eqnarray}
where $I_3$ is a $3$-dimensional unit matrix. It is straightforward to verify that $f_N$ is indefinite in $(\R^3)^N$. Indeed, for a vector $v=x_k-x_j$, $2v^{T}vv^{T}v/\| v \|^4-v^{T}v/\| v \|^2=1>0$; for a vector $v$ satisfying $v=(x_k-x_j)^{\perp}$, $-v^{T}v/\| x_k-x_j \|^2<0$. Therefore, $f_N$ is neither convex nor concave in $(\R^3)^N$. But the following result looks promising.

\begin{lemma}
Each element of the discrete logarithmic energy function $f_N(x)$ involving a pair of points is convex as a function of the geodesic distance.
\label{geodesicConvex}
\end{lemma}
\begin{proof}
In view of~(\ref{expMap}), $x_j=x_k \cos(t)+h_k \sin(t)$ for some unit length $h_k \in \mathcal{T}_{x_k}(\S^{2})$. Using the trigonometric identity $\sin^2\left( \frac{t}{2} \right)=\frac{1-\cos(t)}{2}$, it follows that
\begin{eqnarray}
\| x_k - x_j \| & = & \| x_k - x_k \cos(t)-h_k \sin(t) \| \nonumber \\
 & = & \left( [x_k (1-\cos(t)) -h_k \sin(t)]^{T}[x_k (1-\cos(t)) -h_k \sin(t)] \right)^{\frac{1}{2}} \nonumber \\
 & = &  \left( (1-\cos(t))^2 + \sin^2(t) \right)^{\frac{1}{2}}  \nonumber \\
 & = &  [ 2(1-\cos(t)) ]^{\frac{1}{2}}   \nonumber \\
 & = &  2 \sin \left( \frac{t}{2} \right),
\label{xkjDist}
\end{eqnarray}
and  
\begin{equation}
\frac{d^2}{d t^2} \left( -\log \left[ 2 \sin \left( \frac{t}{2} \right) \right] \right)=\frac{1}{4}\csc^2 \left( \frac{t}{2}  \right)>0. \nonumber
\end{equation}
This shows that $f_N$ is convex as a function of  $t$ along a geodesic.
\hfill \qed
\end{proof}

Unfortunately, the discrete logarithmic energy function $f_N(x)$ is not geodesically  (strictly) convex defined below. 

\begin{definition}
A function $f: S \rightarrow R$ is {\it geodesically (strictly) convex} if (a) $S$ is geodesically  convex, and (b) for each geodesic segment $c: [0,1] \rightarrow \M$ whose image is in $S$ (with $c(0) \neq c(1)$), and $f \circ c: [0,1] \rightarrow \R$ is (strictly) convex. 
\label{convexF}
\end{definition}
This geodesic convexity definition on Riemannian manifold $M$ has a nice property similar to the convex function on~$\R^n$.
\begin{theorem}(\cite[Theorem 11.6]{boumal23})
If $f: S \rightarrow R$ is geodesically  convex, then any local minimizer is a global minimizer. 
\label{localGlobal}
\end{theorem}

A practical way to check the geodesically  convexity is the following criterion.
\begin{theorem}(\cite[Theorem 11.21]{boumal23})
Let $S$ be a geodesically  convex set on a Riemannian manifold $\M$ and let $f: \M \rightarrow \R$ be differentiable in a neighborhood of S. Then, $f: S \rightarrow \R$ is geodesically  convex if and only if for all geodesic segments $c(t): [0,1] \rightarrow \M$ contained in $S$, we have (denoting $x = c(0)$):
\begin{equation}
\forall t \in [0,1], \hspace{0.1in} f(c(t)) \geq f(x) + t \left< \grad f(x), c'(0) \right>.
\label{convexCond}
\end{equation}
\label{criteria1}
\end{theorem}

The following lemma follows from Theorem \ref{criteria1}.
\begin{lemma}
The discrete logarithmic energy function defined in (\ref{smale7P}) is not geodesically convex.
\label{fNnotConvex}
\end{lemma}
\begin{proof}
We establish this claim by considering a simple case. Consider a special case of $f_N(x)$ restricted on $\M=\S^{2} \times \S^{2}$ such that $f_2(x): \S^{2} \times \S^{2} \rightarrow \R$. Let $g(x)=\| x_1 - x_2 \|:  \S^{2} \times \S^{2} \rightarrow \R$ which can be simplified as follows. 
\begin{equation}
\| x_1 - x_2 \| = \left( (x_1 -x_2)^{T}(x_1 -x_2) \right)^{\frac{1}{2}} =\left( 2(1-x_1^{T}x_2) \right)^{\frac{1}{2}}. \nonumber
\end{equation}
Therefore,
\begin{equation}
f_2(c(0))=-\log \|{x}_{1}-{x}_{2}\|=-{\frac{1}{2}} \log \left( 2(1-x_1^{T}x_2) \right).
\label{smale2R}
\end{equation}
Denote $c'(0)=[h_1^{T}, h_2^{T}]^{T}$. In view of~(\ref{expMap}), $g(c(t))$ can be similified as follows.
\begin{eqnarray}
g(c(t))&=& \| x_1(t) - x_2(t) \| = \|  x_1\cos(t)+ h_1\sin(t) -x_2\cos(t)-h_2\sin(t) \| \nonumber \\
&=& \left[ 2-2(x_1^{T}x_2\cos^2(t)+h_1^{T}h_2\sin^2(t))-2\sin(t)\cos(t)(x_1^{T}h_2+x_2^{T}h_1) \right]^{\frac{1}{2}} \nonumber
\end{eqnarray} 
with $g(c(0))=\left( 2(1-x_1^{T}x_2) \right)^{\frac{1}{2}}.$ Therefore,
\begin{eqnarray}
f_2(c(t))=-{\frac{1}{2}} \log \left[ 2-2(x_1^{T}x_2\cos^2(t)+h_1^{T}h_2\sin^2(t))-2\sin(t)\cos(t)(x_1^{T}h_2+x_2^{T}h_1) \right]^{\frac{1}{2}}.
\label{smale2C}
\end{eqnarray}
The special case of (\ref{smale7D}) for $n=2$ is given by
\begin{equation}
\frac{d f_{2}(x)}{d x_k} =-  \left(\frac {(x_1-x_2)}{\|x_{1}-x_{2}\|^2} \right). \nonumber
\end{equation}
The gradient $\grad f_N \in  {\cal T}_x({\bf M})$ can be obtained by using orthogonal projection (see \cite[(3.39)]{boumal23})
\begin{equation}
\grad{ f_{2}(x)} =\frac {1 }{\|x_{1}-x_{2}\|^2} \left[ \begin{matrix}  (I_3-x_1 x_1^{T}) x_2  \\ -(I_3-x_2 x_2^{T}) x_1  \end{matrix} \right]. \nonumber
\end{equation}
It follows that
\begin{eqnarray}
t \left< \grad{ f_{2}(c(t))}, c'(0) \right> = t \frac{h_1^{T} x_2-h_2^{T} x_1}{\|x_{1}-x_{2}\|^2}.
\label{smale7I}
\end{eqnarray}
Let $t=\pi/4$, $x_1=[1, 0, 0]^{T}$ and $x_2=[0, 1, 0]^{T}$, $h_2  \perp   x_1$, $h_1 \parallel x_2$. Then, equations (\ref{smale2R}), (\ref{smale2C}), and (\ref{smale7I}) become
\begin{subequations}
\begin{equation}
f_2(c(0))=- \frac {1 }{2} \log (2) = -0.3466 \nonumber
\end{equation}
\begin{equation}
f_2(c(t))=- \frac {1 }{2} \log (2 - (x_1^{T}x_2+h_1^{T}h_2+x_1^{T}h_2+x_2^{T}h_1))=- \frac {1 }{2} \log (1) =0 \nonumber
\end{equation}
\begin{equation}
t \left< \grad{ f_{2}(c(t))}, c'(0) \right> = \frac {\pi }{4} \left( \frac{1}{\|x_{1}-x_{2}\|^2} \right)=0.3927. \nonumber
\end{equation}
\end{subequations}
Therefore, condition (\ref{convexCond}) does not hold, i.e., $f_2(x)$ is not geodesically convex. This proves the claim.
\hfill \qed
\end{proof}

Consequently, a local minimizer of $f_N(x)$ on $(\S^{2})^N$ may not be a global minimizer according to Lemma~\ref{fNnotConvex} and Theorem~\ref{localGlobal}. This is part of the reason why Smale's 7th problem is difficult because even if an algorithm is guaranteed to converge to a critical point or even a local minimizer, it may not converge to a global minimizer. To further exacerbate the problem, it is well-known that in general, global optimization of nonconvex functions is computationally intractable: broad classes of nonconvex optimization problems—including a problem as simple as indefinite quadratic programming—are NP-hard. Consequently, a polynomial-time algorithm for globally solving all problems in this class would imply P=NP (Vavasis \cite{vavasis92}, 1992). 
Therefore, we consider an easier task of finding a local minimizer. For this reason, we introduce a definition of Locally geodesically convex.

\begin{definition}
A function $f: S \rightarrow R$ is {\it locally, geodesically, and strictly convex} in a neighborhood $S \subset \M$ containing a critical point $\bar{x} \in S$ with $\grad f(\bar{x})=0$ if (a) $S$ is geodesically convex, and (b) for each geodesic segment $c: [0,1] \rightarrow \M$ whose image is in $S$ (with $c(0)=\bar{x} \neq c(1)$), and $f \circ c: [0,1] \rightarrow \R$ is strictly convex. 
\label{localConvexF}
\end{definition}

The following theorem is used to show that the discrete logarithmic energy function $f_N(x)$ is locally, geodesically, and strictly convex.

\begin{lemma}
Let $S$ be a geodesically convex set on a Riemannian manifold $\M$ and let $f: \M \rightarrow \R$ be differentiable in a neighborhood of S. Then, $f: S \rightarrow \R$ is locally geodesically convex if for all geodesic segments $c(t): [0,1] \rightarrow \M$ contained in $S$ with $c(0) = \bar{x} \neq c(1)$ , and 
\begin{equation}
f''(c(t)) \geq 0.  \nonumber
\end{equation}
If 
\begin{equation}
f''(c(t)) > 0. \nonumber
\end{equation}
Then, $f: S \rightarrow \R$ is locally, geodesically, and strictly convex.
\label{criteria2}
\end{lemma}
\begin{proof}
The proof follows directly from Denitition \ref{localConvexF}.
\hfill \qed
\end{proof}

\begin{theorem}
Let $\bar{x}$ be a critical point, i.e., $\grad f_N(\bar{x}) =0$. Assume that $\| x - \bar{x}\| \leq \delta$ and $\grad f_N(x)=y=(y_1, \ldots, y_N) \in \mathcal{T}_{x}((\S^2)^N)$.  The discrete logarithmic energy function $f_N(x)$ defined in (\ref{smale7P}) is locally geodesic convex if for $\forall i<j$, the following condition holds
\begin{equation}
\| x_i - x_j \|^2 >  \frac{2 \| y_i - y_j \|^2}{\| y_i \| + \| y_j \|},
\label{localConvex}
\end{equation}
where $y_i \in \mathcal{T}_{x_i}(\S^2)$ and $y_j \in \mathcal{T}_{x_j}(\S^2)$ are the tangent vectors that defines the geodesic emanating from $x_i$ and $x_j$ respectively.
\label{convexL}
\end{theorem}
\begin{proof}
Let $d_{ij} = x_i -x_j$, $a=\| y_i \|$, $b=\| y_j \|$, $u_i=y_i / \| y_i \|$, $u_j=y_j / \| y_j \|$, $c_i(t)=x_i \cos(at) + u_i \sin(at)$, and  $c_j(t)=x_j \cos(bt) + u_j \sin(bt)$. Then, using Taylor expansions of $\sin(\alpha)$ and $\cos(\alpha)$ for small $y_i$ and $y_j$, we have
\begin{align}
c_i(t) - c_j(t) = d_{ij} + t(y_i - y_j) - \frac{t^2}{2}( \| y_i \|^2 x_i - \| y_j \|^2 x_j ) + \mathcal{O}( \| y \|^3) \nonumber
\end{align}
which is uniformly smooth in $t \in [0,1]$ when $y$ is sufficiently small (or $x$ is sufficiently close to $\bar{x}$). Denote $ D_{ij}(t) = \| c_i(t)- c_j(t) \|^2$. It then follows that
\begin{eqnarray}
D_{ij}(t) & = & \| d_{ij} \|^2 + 2td_{ij}^T(y_i - y_j) + t^2 \| y_i-y_j \|^2- {t^2} d_{ij}^T( \| y_i \|^2 x_i - \| y_j \|^2 x_j ) \nonumber \\
& & + \mathcal{O}( \| y \|^3 \| d_{ij} \| + \| y \|^4) \nonumber \\
 & = &  \| d_{ij} \|^2 + 2t(x_i-x_j)^T (y_i - y_j) + t^2 \| y_i-y_j \|^2- {t^2} (x_i - x_j)^T( \| y_i \|^2 x_i - \| y_j \|^2 x_j )  \nonumber \\
& & + \mathcal{O}( \| y \|^3 \| d_{ij} \| + \| y \|^4)   \nonumber 
\end{eqnarray}
Thus the second derivative of $D_{ij}(t)$ is approximately
\begin{eqnarray}
D_{ij}^{''}(t) &=& 2\| y_i-y_j \|^2- 2 (x_i - x_j)^T( \| y_i \|^2 x_i - \| y_j \|^2 x_j )  + \mathcal{O}( \| y \|^3 \| d_{ij} \| + \| y \|^4)  \nonumber \\
& = &  2\| y_i-y_j \|^2 - 2( \| y_i \|^2 + \| y_j \|^2 - x_i^T x_j \| y_j \|^2 - x_j^T x_i \| y_i \|^2) + \mathcal{O}( \| y \|^3 \| d_{ij} \| + \| y \|^4) \nonumber \\
& = &  2\| y_i-y_j \|^2 - 2[( \| y_i \|^2(1- x_j^T x_i)+ \| y_j \|^2(1-x_i^T x_j )] + \mathcal{O}( \| y \|^3 \| d_{ij} \| + \| y \|^4) \nonumber \\
& = &  2\| y_i-y_j \|^2 - 2( \| y_i \|^2+ \| y_j \|^2)((1- x_j^T x_i)) + \mathcal{O}( \| y \|^3 \| d_{ij} \| + \| y \|^4) \nonumber \\
& = &  2\| y_i-y_j \|^2 -( \| y_i \|^2+ \| y_j \|^2)\| x_i - x_j \|^2 + \mathcal{O}( \| y \|^3 \| d_{ij} \| + \| y \|^4)  \nonumber 
\end{eqnarray}
If (\ref{localConvex}) holds, $D_{ij}^{''}(t) <0$ for small $y$.  In view of~(\ref{localConvex}), $D_{ij} > 0$; since the product of log-concave functions is log-concave, accoring to \cite[Section 3.5]{bv04}, $D_{ij}(t)$ is logarithmically concave, and furthmore
\begin{eqnarray}
-\frac{1}{2} \sum_{i<j} \log \| x_i - x_j \|^2   \nonumber 
\end{eqnarray}
is strictly convex for sufficiently small $y$.
\hfill \qed
\end{proof}

\begin{remark}
Lemma \ref{convexL} indicates that the discrete logarithmic energy function is locally, geodesically, and strictly convex in the neighborhood of every local minimizer $\bar{x}$ satisfying $\grad f_N(\bar{x}) =0$. Therefore, every local minimizer is isolated.
\end{remark}

The convergence analyses of both standard and modified BFGS methods in Euclidean space require the objective function and its gradient and Hessian are Lipschitz continuous. Therefore, we would like to define Lipschitz continuous condition on Riemannian manifold.

\begin{definition}
A function $f: {\bf M}  \rightarrow \R$ on a connected manifold ${\bf M}$ is {\it Lipschitz continuous} if there exists a $L \in \R$, and $\forall x,y \in {\bf M}$,
\begin{equation}
| f(x) - f(y) | \leq L \dist(x,y). \nonumber
\end{equation} 
\end{definition}
Let $v$ denote a tangent vector on ${\cal T}_x({\bf M})$, $\mathcal{O} \subseteq {\cal T}_x({\bf M})$ be the domain of $\Exp_x(tv)$, and $P_{x \rightarrow x_t}(tv)$ denote the parallel transport along $c(t) = \Exp_x(tv)$ from $t=0$ to $t=1$. The following result is proved in \cite{boumal23}.
\begin{theorem}(\cite[Proposition 10.45]{boumal23})
A vector field $V$ on a manifold $\M$ is Lipschitz continuous if there exists an $L>0$, such that $\forall (x,v) \in \mathcal{O}$, the following relation holds.
\begin{equation}
\| P_{x_t \rightarrow x} V(\Exp_x(v)) - V (x) \| \leq L \| v \| \nonumber
\end{equation} 
where $P_{x_t \rightarrow x}$ denotes the inverse of the parallel transportation $P_{x \rightarrow x_t}(tv)$ at $t=1$.
\label{Lipschitz1}
\end{theorem}
The following claims follow immediately from Theorem \ref{Lipschitz1}.
\begin{corollary}
The gradient of a function $f$, $\grad f$, is Lipschitz continuous if there exists an $L>0$ such that for $\forall (x,v) \in \mathcal{O}$,  the following relation holds.
\begin{equation}
\| P_{x_t \rightarrow x} \grad f(\Exp_x(v)) - \grad f (x) \| \leq L \| v \|. \nonumber 
\end{equation} 
\end{corollary}
Forththmore, 
\begin{corollary}(\cite[Proposition 10.50]{boumal23})
The map $\Hess f(x): \mathcal{T}_x(\M) \rightarrow \mathcal{T}_x(\M)$ is Lipschitz continuous if and only if there exists an $L>0$, such that for $\forall (x,v) \in \mathcal{O}$, the following relation holds.
\begin{equation}
\| P_{x_t \rightarrow x} \Hess (\Exp_x(v)) P_{x \rightarrow x_t} - \Hess f(x) \| \leq L \| v \|. \nonumber 
\end{equation} 
\end{corollary}

It would be desirable for the discrete logarithmic energy function $f_N(x)$ associated with problem (\ref{smale7P}) to be Lipschitz continuous on the connected manifold $(\S^2)^N$. Unfortunately, the following lemma shows that this is not the case.

\begin{lemma}
The discrete logarithmic energy function $f_N(x)$ of problem (\ref{smale7P}) is not Lipschitz continuous on the connected manifold $({\S^2})^N$. 
\label{LipschitzCont}
\end{lemma}
\begin{proof}
For simplicity in presentation, we consider the case of $N=2$. Let $x=(x_1, x_2),~y=(y_1, y_2)$ with $x_1, x_2, y_1,y_2 \in {\S^2}$.  Therefore, there are $h \in \mathcal{T}_{(x_1,x_2)}(\S^2 \times \S^2)$, $h_x \in \mathcal{T}_{x_1}(\S^2)$, $h_y \in \mathcal{T}_{y_1}(\S^2)$ with $\| h_x \|=1=\| h_y \|$, and $t_x, t_y, t \in \R$ such that 
\begin{subequations}
\begin{equation}
x_2(t_x)=x_1 \cos(t_x) + h_x \sin(t_x) \nonumber
\end{equation}
\begin{equation}
y_2(t_y)=y_1 \cos(t_y) + h_y \sin(t_y) \nonumber
\end{equation}
\begin{equation}
(y_1(t),y_2(t))=(x_1,x_2) \cos(t) + h \sin(t) \nonumber
\end{equation}
\end{subequations}
Let $c(t)$ be the geodesic connecting $x=(x_1,x_2)$ and $y=(y_1,y_2)$ such that $c(0)=x$ and $c(t)=y$, $c_x(t)$ be the geodesic connecting $x_1$ and $x_2$ such that $c_x(0)=x_1$ and $c_x(t_x)=x_2$, and $c_y(t)$ be the geodesic connecting $y_1$ and $y_2$ such that $c_y(0)=y_1$ and $c_y(t_y)=y_2$. In view of~(\ref{xkjDist}), the logarithmic energies at $x$ and $y$ are given as
\begin{equation}
f_2(x)=-\log \| x_1 - x_2 \| = -\log (2 \sin(t_x/2))
\label{fx}
\end{equation}
\begin{equation}
f_2(y)=-\log \| y_1 - y_2 \| = -\log (2 \sin(t_y/2))
\label{fy}
\end{equation}
and the distance between $x$ and $y$ on ${\S^2} \times {\S^2}$ is given by 
\begin{eqnarray}
\| x -y \| & = & \left<  (y_1-x_1, y_2-x_2), (y_1-x_1, y_2-x_2) \right>^{\frac{1}{2}}  \nonumber \\
& = & ((y_1-x_1)^{T}(y_1-x_1) + (y_2-x_2)^{T}(y_2-x_2) )^{\frac{1}{2}}  \nonumber \\
& = & (4\sin^2(t/2) + 4\sin^2(t/2))^{\frac{1}{2}}  \nonumber \\
& = & 2\sqrt{2} \sin(t/2) \nonumber 
\end{eqnarray}
It follows from (\ref{fx}) and (\ref{fy}) that
\begin{eqnarray}
| f_2(x)-f_2(y) | & = & | -\log (2 \sin(t_x/2)) + \log (2 \sin(t_y/2)) | \nonumber \\
& = & \Big| \log \left( \frac{\sin(t_y/2)}{\sin(t_x/2)} \right) \Big| \nonumber 
\end{eqnarray}
If $x_1 \rightarrow x_2$, then $t_x \rightarrow 0$. In this case, for any large constant $L$, the following inequality
\begin{equation}
| f_2(x) - f_2(y) | \leq  L(2\sqrt{2} \sin(t/2)) = L( \dist(x, y) ) \nonumber 
\end{equation}
will not hold. This completes the proof.
\hfill \qed
\end{proof}

We therefore introduce a definition of {\it locally Lipschitz continuous} in a subset of $S \subset {\bf M}$.
\begin{definition}
Let $S$ be a subset of a connected manifold ${\bf M}$. A function $f: {\bf M}  \rightarrow \R$ on a connected manifold ${\bf M}$ is locally Lipschitz continuous in $S$ if there exists a $L \in \R$, and $\forall x,y \in {S}$,
\begin{equation}
| f(x) - f(y) | \leq L \dist(x,y). \nonumber
\end{equation} 
\end{definition}

\begin{theorem}
Let $S = \{ x \in \M : ~\| x_i - x_j \| \geq C_0, ~ \forall i < j \}$, where  $C_0>0$ is a constant, the discrete logarithmic energy function $f_N: {\bf M}  \rightarrow \R$ on a connected manifold ${\bf M}$ is locally Lipschitz continuous in $S$, which satisfies 
\begin{equation}
| f_N(x) - f_N(y) | \leq   \frac{2\sqrt{N}(N-1)}{C_0^2} d(x,y) := L_1 \dist(x,y).  \nonumber
\end{equation} 
The gradient of $f_N$ is locally Lipschitz continuous in $S$, which satisfies
\begin{equation}
| \grad f_N(x) - \grad f_N(y) | \leq L_2 \dist(x,y).  \nonumber
\end{equation} 
Moreover, the Hessian of $f_N$ is locally Lipschitz continuous in $S$, which satisfies
\begin{equation}
| \Hess f_N(x) - \Hess f_N(y) | \leq L_3 \dist(x,y).   \nonumber
\end{equation} 
\label{localLipschitzFS}
\end{theorem}
\begin{proof}
For each pair of the discrete logarithmic energy function, define $g_{ij} = - \log \| x_i - x_j \| $. Since $\| x_i - x_j \| \geq C_0$, its Enclidean derivatives are
\begin{equation}
\nabla_{x_i}g_{ij} = - \frac{x_i - x_j }{ \| x_i - x_j \|^2}  \nonumber
\end{equation}
and its Riemannian gradient is obtained by an orthogonal projection onto the tangent space $\mathcal{T}_{x_i}(\M)$, which gives
\begin{equation}
\| \grad ({g_{ij}})|_{x_i} \| \leq  \frac{ \| (I_3-x_i x_i ^T)(x_i - x_j ) \|}{ \| x_i - x_j \|^2}  \leq \frac{1}{C_0}.  \nonumber
\end{equation}
Therefore
\begin{equation}
\| \grad f_N(x)|_{x_i}  \| = \left\Vert \sum_{i<j} \grad (-\log \| x_i - x_j \| )|_{x_i} \right\Vert \leq \sum_{i<j} \frac{1}{C_0} \leq \frac{N-1}{C_0}  \nonumber
\end{equation}
and 
\begin{equation}
\| \grad f_N(x)  \|^2 = \sum_{i=1}^N \| \grad f_N(x)|_{x_i}  \|^2  \leq \sum_{i=1}^N\frac{(N-1)^2}{C_0^2}= \frac{N(N-1)^2}{C_0^2}  \nonumber
\end{equation}
This yields
\begin{equation}
\| \grad f_N(x)  \| \leq  \frac{\sqrt{N}(N-1)}{C_0}  \nonumber
\end{equation}
Let $c(t)$ be the minimizing geodesic from $x$ to $y$. For $y$ close enough to $x$ and $t \in [0,1]$, $\| \grad f_N(c(t)) \| \leq \frac{2\sqrt{N}(N-1)}{C_0}$. Therefore
\begin{eqnarray}
| f_N(y) -f_N(x) | & = & \Big| \int_0^1 \frac{d}{dt} f_N (c(t))dt \Big| \nonumber \\
& \leq & \int_0^1 \| \grad f_N(c(t)) \| \| \dot{c} (t) \| dt \nonumber \\
& \leq & \frac{2\sqrt{N}(N-1)}{C_0}  \int_0^1  \| \dot{c} (t) \| dt \nonumber \\
 & = &  \frac{2\sqrt{N}(N-1)}{C_0} d(x,y).  \nonumber
\end{eqnarray}
This proves the first claim.

Define $G(z) = \frac{z}{\| z \|^2}$, then $\frac{d}{dz}G(z) = \frac{I}{\| z \|^2} - 2 \frac{z z^T}{\| z \|^4}$. This yields $\| \frac{d}{dz}G(z) \| \leq \frac{3}{\| z \|^2}$. For $\| z \| \geq \frac{C_1}{2}$, this reduces to 
\begin{equation}
\| \frac{d}{dz}G(z) \| \leq \frac{12}{C_1^2}  \nonumber
\end{equation}
Thus, locally
\begin{eqnarray} \nonumber
\| G(x_i-x_j) -G(P_{y_i \rightarrow x_i} y_i-P_{y_j \rightarrow x_j} y_j) \| & \leq & \frac{12}{C_1^2} \left( \| (x_i-x_j) - (P_{y_i \rightarrow x_i} y_i-P_{y_j \rightarrow x_j} y_j) \| \right) \\ \nonumber & \leq & \frac{12}{C_1^2} (\| x_i-P_{y_i \rightarrow x_i} y_i \| + \| x_j -P_{y_j \rightarrow x_j} y_j \|).  \nonumber
\end{eqnarray}
Therefore, Euclidean gradient of $f_N(x)$ is locally Lipschitz. Since the projection $P_{x_i}=I -x_i x_i^T$ and parallel transportation $P_{y_i \rightarrow x_i}$ on $\S^2$ are smooth in $x_i$, the Riemannian gradient $(\grad f_N(x))_i = - P_{x_i} \sum_{i<j} \frac{x_i-x_j}{\| x_i-x_j \|^2}$ is locally Lipschitz as well.

The proof that the Hessian of $f_N$ is locally Lipschitz continuous is somewhat tedious and is therefore provided in the appendix.
\hfill \qed
\end{proof}

Denote $B_{\delta}(\bar{x}) = \{ x \in (\S^2)^N: \dist(x,\bar{x}) \leq \delta \}$ and $\Hess_{x} f_N[y,y]:=\left< \Hess(\bar{x})[y], y \right>$ the Hessian of $f_N$ on Riemannian manifold evaluated for tangent vector $y \in \mathcal{T}_x(\M)$. Let $\lambda_{\min}(\Hess_{x} f_N)$ and $\lambda_{\max}(\Hess_{x} f_N)$ be defined such that 
\[ 
\lambda_{\min}=\min_{0 \neq  y \in \mathcal{T}_x(\M)}\frac{\Hess_{x} f_N[y,y]}{\| y \|^2}, \hspace{0.1in} \lambda_{\max}=\max_{0 \neq y \in \mathcal{T}_x(\M)}\frac{\Hess_{x} f_N[y,y]}{\| y \|^2}.
\]
The next result follows from locally strical convexity and locally Lipschitz continuous of Hessian of $f_N$.
\begin{theorem}
Let $\bar{x}$ be a critical point with $\grad f_N(\bar{x})=0$ for $\bar{x}_i \neq \bar{x}_j, (i \neq j)$. Then, there exists a small $\delta>0$ and $0<m<1<M$ such that for any point $x$ near $\bar{x}$ satisfying $\dist(x,\bar{x}) \leq \delta$ and the corresponding $y \in \mathcal{T}_x((\S^2)^N)$, the following inequalities hold $$m \| y \|^2 \leq \Hess_{x} f_N[y,y] \leq M \| y \|^2 .$$
\label{corLocal}
\end{theorem}
\begin{proof}
Since $f_N$ is geodesically strictly convex at $\bar{x}$, there is a $\lambda_{\min}>0$ such that $\left< \Hess(\bar{x})[y], y \right> \geq \lambda_{\min} \| y \|^2$ for all $y \in \mathcal{T}_{\bar{x}} ((\S^2)^N)$. Since the Hessian of $f_N$ is geodesically Lipschitz continuous, there exists a neighborhood $U$ of  $\bar{x}$ and $L \geq 0$ such that
\[
\| \Hess(x) - P_{ \bar{x} \rightarrow x} \Hess(\bar{x}) P_{ x \rightarrow \bar{x}} \| \leq L \dist(x,\bar{x}).
\]
Parallel transport is an isometry, so it preserves vector norms and the eigenvalue bounds of the transported Hessian. Since $B_{\delta}(\bar{x})$ lies in $U$ and contains no collision ($x_i \neq x_j$ for $i \neq j$) configurations, for $x \in B_{\delta}(\bar{x}) $ and $y \in \mathcal{T}_x((\S^2)^N)$, let $v=P_{ x \rightarrow \bar{x}} y \in \mathcal{T}_{\bar{x}}((\S^2)^N)$. Then $\| v \| = \| y \|$. The Lipschitz estimate gives
\[
\left< \Hess(x) [y], y \right> \geq L \dist(x,\bar{x}) - \left< \Hess(\bar{x}) [v], v \right>  \geq ( L \delta - \lambda_{\min}) \| y \|^2.
\]
Choose $L =\max \{ L, 2 \lambda_{\min}/\delta \}$, we can ensure $\left< \Hess({x}) [y], y \right> \geq  \lambda_{\min} \| y \|^2$. Thus, let $m= \min \{ \lambda_{\min}, \frac{1}{2} \}$ gives $\left< \Hess(\bar{x})[ y], y \right> \geq m \| y \|^2$.

Let $\lambda_{\max} = \| \Hess(\bar{x}) \|$, The same Lipschitz estimate yields
\[
\left< \Hess(x) [y], y \right> \leq \left< \Hess(\bar{x}) [v], v \right> + L \dist(x,\bar{x}) \leq (\lambda_{\max} + L \delta) \| y \|^2.
\] 
Choose $M= \max \{ \lambda_{\max}+L \delta, 2 \}$. Then $1<M < \infty$, and $\left< \Hess(x) [y], y \right> \leq M \| y \|^2$.
\hfill \qed
\end{proof}

\section{Robust BFGS algorithm on Riemannian manifold}

We start by considering a line search scheme on Riemannian manifold discussed in \cite{rw12,yang07}. To have a proved convergent algorithm, as expected for most optimization algorithms, the selected step size $\alpha_k$ should also meet some quality requirements, one of the requirements on a Riemannian manifold is the satisfaction of the Wolfe conditions \cite{hag18,hga15,rw12}.
\begin{subequations}
	\begin{gather}
		f(x^{k+1}) \le f(x^k)+\sigma_1 \alpha_k \grad f(x^k)^{T} d^k, \label{C1} \\
		d^{k^{T}} P_{x^{k+1} \rightarrow x^k}(\grad f(x^{k+1})) \geq \sigma_2 \grad f(x^k)^T d^k,  \label{C2}
	\end{gather}
	\label{WolfeC}
\end{subequations}
where $P_{x^{k+1} \rightarrow x^k}(\grad f(x^{k+1}))$ is a parallel transport of $\grad f(x^{k+1})$ along a geodesic defined by $d^{k}$ to the tangent plane $\mathcal{T}_{x^k}(\M)$, and $0 < \sigma_1 < \sigma_2<1$. Conditions (\ref{WolfeC}) are extensions of the classical Wolfe conditions \cite{wolfe69,wolfe71}. Given the search direction $d^k$, we have Armijo search algorithm on Riemannian manifold.

\begin{algorithm} {\bf Armijo search on Riemannian manifold} \\
\begin{algorithmic}[1] 
	\STATE Data:  $\epsilon>0$ and initial $x^0 \in {\bf M}$
	\FOR{ k=0,1,2,...}
		\STATE if $\| \grad f(x^k) \|< \epsilon$, stop
		\STATE Determine some descent tangent vector $d^k \in  \mathcal{T}_{x^k}({\bf M})$
		\STATE Set $\alpha_{k}=1$
		\WHILE{Wolfe conditions are not met}
			\STATE Set $\alpha_{k}= \alpha_{k}/2$
		\ENDWHILE
		\STATE Update $x^{k+1}= {\Exp}_{x^k}(\alpha_{k} d^k)$
		\STATE $k \leftarrow k+1$
	\ENDFOR
\end{algorithmic}
\label{armijoRiemann}
\end{algorithm}

When $d^k=-\grad f(x^k)$, the algorithm is the steepest decent on Riemannian manifold, its global convergence is analyzed in \cite{smith94,yang07}. When $d^k$ takes the Newton direction on Riemannian manifold, the convergence rate is quadratic \cite{smith94,yang07,rw12} but the algorithm may fail to converge globally. To have an update scheme on Riemannian manifold that possess nice property for both global and local convergence, Riemannian BFGS algorithms were proposed \cite{bm06,gabay82,hga15,qga10,rw12}, among them, Ring and Wirth [21] were the first to establish both global and local convergence results in a general setting under the assumption that the optimization problem satisfies a Riemannian version of convexity. This restriction was removed in a fairly recent work \cite{hag18} which was inspired by the work on Euclidean space \cite{lf01a,lf01b}. A more recently developed robust BFGS algorithm--whose behavior resembles that of the steepest descent method when the iterates are far from a local minimizer and gradually transitions to that of the BFGS method as the iterates approach the minimizer--was proposed \cite{yang24}. Its desirable global and local convergence properties are established and its computational merit has been demonstrated by testing a larger benchmark problems than other modified BFGS algorithms. We discuss an extension of the robust BFGS to Riemannian manifolds and apply the extended algorithm for Smale's 7th problem.

The extension involves the use of the exponential map and parallel transport. By incorporating a robust update strategy, the robust Riemannian BFGS (RRBFGS) inherits the global convergence properties of the steepest-descent method while retaining the superlinear local convergence behavior of the classical BFGS algorithm. Owing to the close relationship between the robust BFGS method and its Riemannian extension, we first present the robust BFGS algorithm in Euclidean space before introducing RRBFGS.

The robust BFGS incorporates the merits of steepest descent method (globally convergent) and classical BFGS (fast convergent rate). Instead of the strategy used in BFGS to optimize a quadratic system 
\begin{equation}
	m_k(d^k) = f(x^k) + \nabla f(x^k)^{T} d^k + \frac{1}{2} d^{k^{T}} B^k d^k, \nonumber
\end{equation}
in every iteration $k$, where $B^k$ is an approximation of the Hessian $H^k$ of the $f(x^k)$ at iteration $k$, the robust BFGS optimizes a related quadratic system 
\begin{equation}
	n_k(d^k) = f(x^k) + \nabla f(x^k)^{T} d^k+ \frac{1}{2} d^{k^{T}}  (\gamma_k I + (1-\gamma_k)B^{k} ) d^k = f(x^k) + \nabla f(x^k)^{T} d^k + \frac{1}{2} d^{k^{T}} E^{k} d^k,
 \nonumber	
\end{equation}
where $\gamma_k \in [0,1]$ is dynamically updated in every iteration and
\begin{equation}
	E^{k+1}=\gamma_k I + (1-\gamma_k)B^{k+1}.
	\label{Ekp1}
\end{equation}
It is shown in \cite{yang15,yang24} that if $\gamma_k=0$, the robust BFGS is reduced to the classical BFGS which has a superlinear convergence rate; if $\gamma_k=1$, the robust BFGS is reduced to the steepes descent which is globally convergent. The search direction of $d^k$ can be obtained by 
\begin{equation}
	d^k=-(E^{k})^{-1}  \nabla f(x^k), 
	\label{calMBFGS}
\end{equation}
Given $d^k$, the search for optimizer can be performed by finding an $\alpha_k$ such that the next iterate
\begin{equation}
	x^{k+1} = x^k + \alpha_k d^k
\label{updateX}
\end{equation}
will satisfy the Wolfe conditions. 

It is clear from (\ref{calMBFGS}), we need to have an efficient updated formula to calculate $E^{k}$ in order to get a search direction $d^k$. To this end, we need the following notations.
\begin{equation}
	s^k=x^{k+1}-x^k,  \nonumber
\end{equation}
\begin{equation}
	y^k=\nabla f(x^{k+1}) - \nabla f(x^{k}),  \nonumber
\end{equation}
\begin{equation}
	z^k = \gamma_k s^k +(1-\gamma_k)y^k  \nonumber
\end{equation}
where $\gamma_k$ is a parameter to be carefully selected. It has been shown in \cite{yang24} that $E^{k}$ can be obtained using the following update formula.
\begin{equation}
	E^{k+1}=E^k-\frac{E^k s^k s^{k^{T}} E^k}{s^{k^{T}}E^k s^k}
	+\frac{z^k z^{k^{T}}}{z^{k^{T}} s^k},
	\label{arcBFGS}
\end{equation}
To avoid the computation of the inverse matrix of $(E^{k})^{-1}$, using the Sherman-Morrison-Woodbury formula \cite[page 51]{gv89} for (\ref{arcBFGS}), the robust BFGS update is given by
\begin{equation}
	\left( E^{k+1} \right)^{-1}=
	\left(I-\frac{ s^{k} z^{{k}^{T}}}{z^{{k}^{T}} s^{k}}\right) \left( E^{k}  \right)^{-1}
	\left( I-\frac{z^{k} s^{k^{T}}}{z^{{k}^{T}} s^{k}}\right)
	+\frac{s^{k} s^{{k}^{T}}}{z^{{k}^{T}} s^{k}}.   \nonumber
\end{equation}

Given the robust BFGS algorithm presented above, its Riemannian counterpart can be obtained by representing vectors in tangent space and transporting tangent vectors between tangent spaces so that all vector operations are performed in the same tangent space. This leads to the revised formulas on Riemannian manifolds (see \cite[(3.39)]{boumal23} and \cite{hag17}).
\begin{equation}
	\grad f(x^{k}) = (I-x^k x^{k^{T}})  \nabla f(x^{k}) = P_{x^k}^{\perp}  \nabla f(x^{k}),
	\label{gradf}
\end{equation}
\begin{equation}
d^k=- (E^{k})^{-1}  \grad f(x^{k}),
	\label{calMBFGSR}
\end{equation}
\begin{equation}
	s^k=x^{k+1}-x^k=P_{x^k \rightarrow x^{k+1}} (\alpha_k d^k),
	\label{skR}
\end{equation}
\begin{equation}
	y^k=\grad f(x^{k+1}) - P_{x^{k} \rightarrow x^{k+1}}(\grad f(x^{k})),
	\label{ykR}
\end{equation}
where $P_{x^k}^{\perp}(v):=(I-x^k x^{k^{T}}) v$ is an orthogonal projection that projects a vector $v$ on to $\mathcal{T}_{x^k}((\S^2)^N)$. Therefore, $d^k \in  \mathcal{T}_{x^k}((\S^2)^N)$, but $s^k$ and $y^k \in  \mathcal{T}_{x^{k+1}}((\S^2)^N)$. Since $s^k$, $y^k \in  \mathcal{T}_{x^{k+1}}((\S^2)^N)$, for a scalar parameter $\gamma$, it follows that
\begin{equation}
	z^k = \gamma_k s^k +(1-\gamma_k)y^k \in   \mathcal{T}_{x^{k+1}}((\S^2)^N).
	\label{zkR}
\end{equation}
Let 
\begin{equation}
\left( \tilde{E}^{k} \right)^{-1}=P_{x^k \rightarrow x^{k+1}} \left( {E}^{k} \right)^{-1} P_{x^{k+1} \rightarrow x^k}.
	\label{tE1R}
\end{equation}  
the RRBFGS update is given by 
\begin{equation}
	\left( {E}^{k+1} \right)^{-1}=
	\left(I-\frac{ s^{k} z^{{k}^{T}}}{z^{{k}^{T}} s^{k}}\right) \left( \tilde{E}^{k}  \right)^{-1}
	\left( I-\frac{z^{k} s^{k^{T}}}{z^{{k}^{T}} s^{k}}\right)
	+\frac{s^{k} s^{{k}^{T}}}{z^{{k}^{T}} s^{k}}.
	\label{E1R}
\end{equation}

The key idea of the robust Riemannian BFGS is to dynamically update $E^k$ (see \eqref{Ekp1}) which is essentially a combination of the steepest descent and the Newton method. To ensure that the idea works well, it is imperative to select the correct $\gamma_k$ dynamically in every iteration, which is given as follows:
\begin{equation}
	\check{\gamma}_k=\begin{cases} \frac{m s^{k^{T}} s^k- y^{k^{T}} s^k}{ s^{k^{T}} s^k- y^{k^{T}} s^k} & \text{if } s^{k^{T}} s^k- y^{k^{T}} s^k \neq 0 \\
0  & \text{otherwise }
\end{cases}
\label{gammak}
\end{equation}
\begin{equation}
	\begin{array}{ll}
		(\bar{\gamma}_k,\underline{\gamma}_k) & = 
\begin{cases} \frac{( s^k-y^k)^{T}(M s^k-2 y^k) \pm \sqrt{(( s^k- y^k)^{T}(M s^k-2 y^k))^2-4( s^k- y^k)^{T}( s^k- y^k) y^{k^{T}}(y^k-M s^k)}} 	{2( s^k- y^k)^{T}(s^k- y^k)}   & \text{ if } s^k \neq y^k \\
0 &  \text{ if } s^k = y^k  \end{cases}
\\
& =  \begin{cases} \frac{( s^k- y^k)^{T}(M s^k-2 y^k) \pm  \sqrt{(M s^{k^{T}}( s^k- y^k))^2+4(M-1)( s^{k^{T}} s^k y^{k^{T}} y^k-( y^{k^{T}} s^k)^2)}}{2( s^k- y^k)^{T}( s^k- y^k)} & \text{ if }  s^k \neq y^k \\
0 &  \text{ if } s^k = y^k  \end{cases},
	\end{array}
	\label{gamma4}
\end{equation}
and 
\begin{equation}
	\begin{cases}
	\gamma_{k} \in [ \max \{ 0, \check{\gamma}_k, \underline{\gamma}_k \}, 1  ]  & 	\text{if }  s^{k^{T}}s^k > y^{k^{T}}s^k  \\
	\gamma_{k} \in [ 0,1] & \text{if }  s^{k^{T}}s^k = y^{k^{T}}s^k  \\
	\gamma_k \in [\max \{ 0, \underline{\gamma}_k \},  1  ] & \text{if }  s^{k^{T}}s^k < y^{k^{T}}s^k.
	\end{cases}
	\label{gamma}
\end{equation}

Therefore, the RRBFGS algorithm is presented as follows:

\begin{algorithm} {\bf Robust Riemannian BFGS Algorithm (RRBFGS)} \\
\begin{algorithmic}[1] 
	\STATE Data:  $0<\epsilon$, $0<m<1<M<\infty$, initial $x^0$, and $\grad f(x^0)$.
	\STATE if $\grad f(x^0)<\epsilon$, stop.
	\STATE $d^0 = -\grad f(x^0)$, $\gamma_0=0$, and $E^0=I$.
	\FOR{ k=0,1,2,...}
        		\STATE Determine $\alpha_k$ using Armijo search to meet Wolfe conditions; \label{stepSearch}
       		\STATE Set $x^{k+1}=\Exp_{x^k}(\alpha_k d^k)$; 
		\STATE Calculate gradient $ \grad f(x^{k+1})$; 
		\STATE If $\|  \grad f(x^{k+1}) \|<\epsilon$, stop;
		\STATE Compute $s^{k}=P_{x^k \rightarrow x^{k+1}} (\alpha_k d^k)$ and $y^{k}=\grad f(x^{k+1}) - P_{x^{k} \rightarrow x^{k+1}}(\grad f(x^{k}))$; \label{step8} 
		\STATE Select $\gamma_{k}$ and set $\gamma_k = 0$ if $m s^{k^T}s^k \leq y^{k^T} s^k$ and $y^{k^T} y^k \leq M y^{k^T} s^k$; \label{selectGamma}
		\STATE Compute $z^{k}=\gamma_{k}s^k-(1-\gamma_{k})y^{k}$; \label{step9}
		\STATE Update $\left(E^{k+1}\right)^{-1}$ using (\ref{tE1R}) and (\ref{E1R}); \label{updateE}
		\STATE Compute search direction $d^{k+1}=-(E^{k+1})^{-1}  \grad f(x^{k+1})$;
		\STATE $k \leftarrow k+1$;
	\ENDFOR
\end{algorithmic}
\label{newAlgo}
\end{algorithm}

\begin{remark}
When it is applied to Smale's $7$th-problem, the proposed RRBFGS algorithm will be very efficient because of the special property of $(\S^2)^N$.
\end{remark}

\section{Convergence analysis for RRBFGS}

First, we introduce the concept of descent direction of $f \in \mathcal{F}(\M)$.

\begin{definition}
Assume that $\grad f(x^k) \neq 0$, a search direction $d^k \in \mathcal{T}_{x^k}(\M)$ is descent at $x^k$ if $\grad f(x^k)^T d^k < 0$.
\end{definition}

\subsection{Global convergence}\label{global}

The focus of this subsection is to prove: for the function $f_N$ defined in \eqref{smale7P}, Algorithm~\ref{newAlgo} is globally convergent. 

For $f \in \mathcal{F}(\M)$ and any smooth curve $c$ on $\M$ such that $c(0)=x$ and $c'(0) = v$, $f(c(t))$ can be expressed as \cite[(5.26)]{boumal23}:
\begin{equation}
f(c(t)) = f(x) + t \left< \grad f(x), v \right> + \mathcal{O}(t^2).    \nonumber
\end{equation}
Therefore, the steepest descent direction $v = -\grad f(x^k)$ is a descent direction at $x^k$. Since $f_N$ is geodesically strictly convex near $\bar{x}$ with $\grad f_N(\bar{x}) = 0$, the direction$$d^k = -\Hess f_N(x^k) \grad f_N(x^k)$$is also a descent direction within a neighborhood $B_{\delta}(\bar{x})$ of $\bar{x}$. Assuming that $f_N$ is locally Lipschitz and bounded below along a descent direction $d^k$, the following lemma establishes the existence of a step size $\alpha_k$ satisfying the Riemannian Wolfe conditions. Our proof adapts the argument in \cite{hhy18}, which itself follows the Euclidean proof in \cite{noc99}, but differs from both \cite{hhy18,noc99} by leveraging the local Lipschitz continuity and lower boundedness of $f_N$.

\begin{lemma}
Assume $\| x_i - x_j \| \geq \delta>0$ for $\forall i \neq j$. Then $f_N(x)$ is bounded below.  Assume furthermore that $d^k$ is a descent direction, and $c(t)$ is a geodesic satisfying $c(0)=x$ and $\dot{c}(0)=d^k$, then, there is a small $\alpha_k>0$ in Step~\ref{stepSearch} of Algorithm~\ref{newAlgo} and $0 < \sigma_1 < \sigma_2<1$ such that the Wolfe conditions defined in (\ref{WolfeC}) hold.
\label{Wolfe}
\end{lemma}
\begin{proof}
By the definition of $f_N(x)$, if $\| x_i - x_j \| \geq \delta>0$ for $\forall i \neq j$, then $f_N(x)$ is bounded below. Since the univariate function $\phi(\alpha) = f_N(x^k+\alpha d^k)$ is bounded below for all $\alpha>0$ and since $d^k$ is descent, for $0<\sigma_1<1$, the straight line $\ell (\alpha) = f_N(x^k) + \alpha \sigma_1 \grad f_N(x^k)^T d^k$ must intersect the graph of $\phi$ at least once. Let $\alpha'>0$ denote the smalles intersecting value of $\alpha$, that is 
\begin{equation}
f_N(x^k+\alpha' d^k) = f_N(x^k) + \alpha' \sigma_1  \grad f_N(x^k)^T d^k.
\label{intersect}
\end{equation}
The sufficiently decreasing condition of (\ref{C1}) clearly holds for all $\alpha \in (0, \alpha']$. Using the mean value theorem, there exists an $\alpha_k  \in (0, \alpha']$ such that 
\begin{equation}
f_N(x^k+\alpha' d^k) - f_N(x^k) = \alpha' P_{x^{k+1}\rightarrow x^k} \grad f_N(x^k +\alpha_k d^k)^T d^k,
\label{meanThm}
\end{equation}
where $x^{k+1}=x^k +\alpha_k d^k$. Combining \eqref{intersect} and \eqref{meanThm} yields
\[
 \alpha' P_{x^{k+1}\rightarrow x^k} \grad f_N(x^{k+1})^T d^k = \alpha' \sigma_1  \grad f_N(x^k)^T d^k >  \alpha' \sigma_2  \grad f_N(x^k)^T d^k .
\]
or equivalently
\[
P_{x^{k+1}\rightarrow x^k} \grad f_N(x^k +\alpha_k d^k)^T d^k > \sigma_2  \grad f_N(x^k)^T d^k.
\]
This shows that $\alpha_k$ satisfies the curvature condition \eqref{C2} and the sufficiently decreasing condition of (\ref{C1}).
\hfill \qed
\end{proof}

To simplify notation, we denote $\grad f_N(x^{k+1})$ and $\grad f_N(x^{k})$ by $g^{k+1}$ and $g^k$, respectively. Since $\alpha_k$ satisfies the Wolfe conditions, we obtain the following result.

\begin{lemma}
Suppose that Wolfe conditions hold for some $\alpha_k>0$ and $d^k$ is a descent direction. Then $y^{k^T} s^k >0$, i.e., both $y^k \neq 0$ and $s^k \neq 0$. Furthermore, $s^{k^T}z^k>0$ holds, hence $z^k \neq 0$.
\label{zksk}
\end{lemma}
\begin{proof}
Since parallel transport is isometric, it follows from \eqref{ykR}, \eqref{skR}, and \eqref{C2}
\begin{eqnarray}
y^{k^T}s^k & = & [g^{k+1} - P_{x^{k} \rightarrow x^{k+1}} g^{k} ]^T P_{x^k \rightarrow x^{k+1}} (\alpha_k d^k) \nonumber \\
 & = & P_{x^{k+1} \rightarrow x^{k}} [g^{k+1} - P_{x^{k} \rightarrow x^{k+1}} g^{k} ]^T \alpha_k d^k \nonumber \\
 & = & [P_{x^{k+1} \rightarrow x^{k}}  g^{k+1} - g^{k} ]^T \alpha_k d^k \nonumber \\
 & \geq &  \alpha_k \sigma_2 g^{k^T} d^k  -  \alpha_k g^{k^T} d^k  \nonumber \\
 & = & -(1-\sigma_2)  \alpha_k g^{k^T} d^k>0. \nonumber
\end{eqnarray}
The last inequality holds because $d^k$ is a descent direction. This proves $y^k \neq 0$ and $s^k \neq 0$. Pre-multiplying $s^{k^T}$ to both sides of \eqref{zkR} yield $s^{k^T}z^k>0$. This shows $z^k \neq 0$.
\hfill \qed
\end{proof}

Since $s^k$, $y^k$, and $z^k$ all lie in the tangent space $T_{x^{k+1}}(\M)$, parallel transport is not required when operations involve only these vectors and scalars. Consequently, the following result from \cite{yang26} holds. For completeness, we include a proof below.

\begin{lemma}[\cite{yang26}]
Let $\gamma_k$ be selected as (\ref{gamma}) and $0<m<1<M<\infty$. Asssume that $z^{k^{T}} s^k >0$. Then, the following inequalities hold.
\begin{equation}
m \le \frac{z^{k^{T}} s^k}{ s^{k^{T}} s^k} \,\,\,\,\, \text{and} \,\,\,\,\,
\frac{ z^{k^{T}} z^k}{ z^{k^{T}} s^k} \le M ,
\label{conditions}
\end{equation}
where $m$ and $M$ are consistent to the ones in Theorem \ref{corLocal}. Moreover, if
\begin{equation}
m \le \frac{y^{k^{T}} s^k}{ s^{k^{T}} s^k} \,\,\,\,\, \text{and} \,\,\,\,\,
\frac{ y^{k^{T}} y^k}{ y^{k^{T}} s^k} \le M,
\label{conditionsA}
\end{equation}
then, the formula (\ref{gamma}) is reduced to $\gamma_k \in [0,1]$.
\label{conditionM}
\end{lemma}
\begin{proof}
First, we show that if $\gamma_k$ is selected based on the following condition
\begin{equation}
\left\{ 
\begin{array}{ll}
\gamma_k \in [\max \{ \check{\gamma}_k, 0 \}, 1] &
\text{if }  s^{k^{T}}s^k > y^{k^{T}}s^k , \\
\gamma_k \in [0, 1],  &
\text{if } s^{k^{T}}s^k = y^{k^{T}}s^k, \\
\gamma_k \in [0, 1 ], &
\text{if } s^{k^{T}}s^k < y^{k^{T}}s^k
\end{array} \right.
\label{gamma1}
\end{equation}
then the first inequality of (\ref{conditions}) holds. To this end, we write equivalent inequalities of $m \le \frac{z^{k^{T}} s^k}{ s^{k^{T}} s^k}$ as follows:
\begin{eqnarray}
& z^{k^{T}}s^k=(\gamma_k s^{k^{T}} +(1-\gamma_k) y^{k^{T}} )s^k 
\ge m s^{k^{T}}s^k \nonumber \\
\iff & \gamma_k(s^{k^{T}}s^k-y^{k^{T}}s^k)\ge m s^{k^{T}}s^k-y^{k^{T}}s^k.
\label{add1}
\end{eqnarray}
Since $m<1$, $\gamma_k \in [0,1]$, and $s^{k^{T}}s^k >0$, it follows
\begin{equation}
s^{k^{T}}s^k-y^{k^{T}}s^k > m s^{k^{T}}s^k-y^{k^{T}}s^k.
\label{add2}
\end{equation}
Let
\begin{equation}
\check{\gamma}_k=\begin{cases} \frac{m s^{k^{T}} s^k- y^{k^{T}} s^k}{ s^{k^{T}} s^k- y^{k^{T}} s^k}, & \text{if } s^{k^{T}} s^k- y^{k^{T}} s^k \neq 0 \\
0, & \text{otherwise.}
\end{cases}
\nonumber 
\end{equation}
We divide the discussion into three cases given in (\ref{gamma1}): Case (a) if $s^{k^{T}} s^k- y^{k^{T}} s^k >0$, since $s^{k^{T}}s^k>m s^{k^{T}} s^k$, it follows that $\check{\gamma}_k<1$. Since $\gamma_k \in [0,1]$, it follows that if we select ${\gamma}_k$ satisfying $1 \ge {\gamma}_k \ge \max \{ \check{\gamma}_k, 0 \}$, or equivalently $\gamma_k \in [\max \{ \check{\gamma}_k, 0 \},1]$, then (\ref{add1}) holds. Case (b) if $s^{k^{T}} s^k-y^{k^{T}} s^k =0$, it follows from (\ref{add2}) that $0>m s^{k^{T}} s^k-y^{k^{T}} s^k$, and inequality (\ref{add1}) holds for any $\gamma_k \in [0,1]$. Since $\gamma_k = 0$ means that the standard BFGS direction is selected, we prefer to select the smallest possible value of $\check{\gamma}_k=0$ when $x^k$ is close to the minimizer. Case (c) if $s^{k^{T}}s^k-y^{k^{T}}s^k <0$, we have $m s^{k^{T}}s^k-y^{k^{T}}s^k <s^{k^{T}}s^k-y^{k^{T}}s^k <0$ which shows $\check{\gamma}_k>1$. In this case, for any $\gamma_k \in [0,1]$, inequality (\ref{add1}) holds. Clearly, (\ref{add1}) holds means $m \le \frac{z^{k^{T}} s^k}{ s^{k^{T}} s^k}$ holds.

Next, we show if the following condition
\begin{equation}
\gamma_k \in [\max \{ 0, \underline{\gamma}_k \}, \min \{ \bar{\gamma}_k, 1 \} ]
\nonumber 
\end{equation}
holds, then the second inequality of (\ref{conditions}) holds. To this end, we provide two equivalent inequalities of $\frac{ z^{k^{T}} z^k}{ z^{k^{T}} s^k} \le M$ as follows:
\begin{subequations}
\begin{align}
& z^{k^{T}}z^k=(\gamma_k s^k +(1-\gamma_k)y^k )^{T}(\gamma_k s^k +(1-\gamma_k)y^k ) 
\le M (\gamma_k s^k +(1-\gamma_k)y^k )^{T}s^k \label{a}\\
\iff & p(\gamma_k) \equiv \gamma_k^2(s^k-y^k)^{T}(s^k-y^k) 
+ \gamma_k(s^k-y^k)^{T}(2y^k-Ms^k)+y^{k^{T}}(y^k-Ms^k) \le 0. \label{b}
\end{align}
\label{Mcondition}
\end{subequations}
If $s^k \neq y^k$, $p(\gamma_k)$ is a quadratic and convex function of 
$\gamma_k$. Since $M>1$, it is easy to see that the strict inequality of (\ref{a}) holds for $\gamma_k=1$, hence $p(1)<0$. Therefore $p(\gamma_k)=0$ has two solutions $\underline{\gamma}_k$ and 
$\bar{\gamma}_k$ satisfying $\underline{\gamma}_k<1<\bar{\gamma}_k$ and for any $\gamma_k \in [\underline{\gamma}_k, \bar{\gamma}_k]$, (\ref{a}) holds. From (\ref{b}), if $s^k \neq y^k$,
\begin{equation}
\begin{array}{ll}
\underline{\gamma}_k & = \frac{(s^k-y^k)^{T}(Ms^k-2y^k)-
\sqrt{((s^k-y^k)^{T}(Ms^k-2y^k))^2-4(s^k-y^k)^{T}(s^k-y^k)y^{k^{T}}(y^k-Ms^k)}}
{2(s^k-y^k)^{T}(s^k-y^k)}  \\
& = \frac{(s^k-y^k)^{T}(Ms^k-2y^k)-
\sqrt{(Ms^{k^{T}}(s^k-y^k))^2+4(M-1)(s^{k^{T}}s^ky^{k^{T}}y^k-(y^{k^{T}}s^k)^2)}}
{2(s^k-y^k)^{T}(s^k-y^k)}.
\end{array}
\nonumber 
\end{equation}
If $s^k = y^k$, then, inequality (\ref{b}) reduces to $(1-M)y^{k^{T}}y^k \le 0$ which holds for $\forall {\gamma}_k \in [0,1]$. Therefore, we may set $\underline{\gamma}_k=0$.
Since $\gamma_k \in [0,1]$, we can select
\begin{equation}
\gamma_k \in [\max \{ 0, \underline{\gamma}_k \},  1  ].
\label{gamma3}
\end{equation} 
Combining (\ref{gamma1}) and (\ref{gamma3}), we conclude that if
\begin{equation}
	\begin{cases}
		\gamma_{k} \in [ \max \{ 0, \check{\gamma}_k, \underline{\gamma}_k \}, 1  ]  &
		\text{if }  s^{k^{T}}s^k > y^{k^{T}}s^k , \\
		\gamma_{k} \in [ 0,1] & \text{if }  s^{k^{T}}s^k = y^{k^{T}}s^k , \\
		\gamma_k \in [\max \{ 0, \underline{\gamma}_k \},  1  ] & \text{if }  s^{k^{T}}s^k < y^{k^{T}}s^k, 
	\end{cases}
\nonumber 
\end{equation}
holds, then, both inequalities of (\ref{conditions}) hold.

Finally, if the first inequality of  (\ref{conditionsA}) holds, i.e., $m s^{k^{T}}s^k-y^{k^{T}}s^k \leq 0$, then for any $\gamma_k \in [0 ,1]$ the first inequality of (\ref{add1}) holds, this means $\check{\gamma}_k =0$. If the second inequality of  (\ref{conditionsA}) holds, i.e., $y^{k^{T}}(y^k-Ms^k) \le 0$, then $p(0) \le 0$, this means $\underline{\gamma}_k \leq 0$. Substituting $\check{\gamma}_k =0$ and $\underline{\gamma}_k \leq 0$ into (\ref{gamma}) yields $\gamma_k \in [0,1]$.
\hfill \qed
\end{proof}

We observe that the hypotheses of Lemma \ref{conditionM} are satisfied, as shown in Lemma \ref{zksk}. Lemma \ref{conditionM} then yields the following results.
\begin{lemma}
Assume that $\gamma_k$ is selected according to (\ref{gamma}), and $E^0 = I \succ 0$ is selected in Algorithm \ref{newAlgo}. Then $E^{k}\succ 0$ and $(E^{k})^{-1}\succ 0$ for all $k >0$.
	\label{succE}
\end{lemma}
\begin{proof}
The proof mimics the one given in \cite{yang26} but in the frame of Riemannian manifold. In view of the first inequality of (\ref{conditions}), we must have $z^{k^{T}} s^k >0$. Since $(E^0)^{-1} =I \succ 0$, equation (\ref{E1R}) implies that  $(E^{k})^{-1}\succ 0$ for all $k >0$ because of the following reason: For any $v \in \mathcal{T}_{x^{k+1}}(\M)$, if $v \neq 0$ and $v^{T} s^k =0$, then  $v^{T}(E^{k+1})^{-1}v=v^{T}(\tilde{E}^{k})^{-1}v >0$; if $v \neq 0$ and $v^{T} s^k \neq 0$, since $\frac{v^{T}s^{k} s^{{k}^{T}}v}{z^{{k}^{T}} s^{k}}>0$ due to Lemma \ref{zksk}, it follows $v^{T}(E^{k+1})^{-1}v>0$. Therefore, $(E^{k+1})^{-1} \succ 0$, so $E^{k+1}\succ 0$.
\hfill \qed
\end{proof}

Since $E^{k} \succ 0$ for all $k \geq 0$, pre-multiplying both sides of \eqref{calMBFGSR} by $\grad f(x)^T$ yields the following claim.
\begin{lemma}
Assume that $x^k$ is not a critical point, i.e., $\grad f(x^k) \neq 0$. Then, the search direction $d^k$ of RRBFGS defined in  \eqref{calMBFGSR} is a descent direction.
\label{gradfNdescent}
\end{lemma}

The global convergence depends also on the quality of the search direction $d^k$ which is measured by
\begin{equation}
\cos(\theta)= - \frac{\grad f(x^k)^T d^k}{\| \grad  f(x^k) \| \|  d^k \|}. \nonumber
\end{equation}
Since $\grad f(x^k)$ and $d^k$ are all on $\mathcal{T}_{x^k}(\M)$, no parallel transportation is involved in the calculation of $\cos(\theta)$. The global convergence proof is based on an extension of Zoutendijk theorem \cite{zoutendijk70} from Euclidean space to Riemannian manifold.
\begin{theorem} 
Suppose that $f$ is bounded below in $\M$ and  that $f$ is continuously twice differentiable in an open set $\mathcal{O}$ containing the level set $\mathcal{L} = \{x : f(x) \leq f(x^0) \}$ where $x^0$ is the initial point without collision. Assume further that $d^k$ is a descent direction and $\alpha_k$  satisfies the Wolfe conditions, and $\grad f(x^k)$ is locally Lipschitz continuous on $\mathcal{O}$, i.e., there exists a constant $L>0$ such that
\begin{equation}
\| P_{x_t \rightarrow x} \grad f(\Exp_x(v)) - \grad f(x) \| \leq L \| v \|, \hspace{0.1in} \mbox{ for all } \forall (x, v) \in \mathcal{O}. \nonumber
\end{equation}
Then
\begin{equation}
\sum_{k\geq 0} \cos^2(\theta) \| \grad f(x^k) \|^2 \leq \infty. 
\label{zout}
\end{equation}
\label{Zoutendijk}
\end{theorem}
\begin{proof}
Our proof mimics the one in \cite{noc99}. From (\ref{C2}) and (\ref{updateX}), we have that
\begin{equation}
(P_{x^{k+1} \rightarrow x^k}g^{k+1}-g^{k})^T d^k =(\sigma_2 -1) g^{k^T} d^k. \nonumber
\end{equation}
while the locally Lipschitz continuous of the gradient of $f$ implies that
\begin{equation}
(P_{x^{k+1} \rightarrow x^k} \grad f(x^{k+1}) - \grad f(x^{k}))^T d^k \leq \alpha_k L \| d^k \|^2. \nonumber
\end{equation}
Combining these two relations yields
\begin{equation}
\alpha_k \geq \frac{(\sigma_2 -1)}{L} \frac{g^{k^T} d^k}{\| d^k \|^2}. \nonumber
\end{equation}
Substituting this inequality into the first Wolfe condition \eqref{C1} yields
\begin{equation}
f(x^{k+1}) \leq f(x_k) - \sigma_1 \frac{(1- \sigma_2)}{L} \frac{(g^{k^T} d^k)^2}{\| d^k \|^2}=f(x^k) - C \cos^2(\theta_k) \| g^k \|^2 \nonumber
\end{equation}
where $C=\sigma_1 \frac{(1- \sigma_2)}{L}$. This inequality can be rewritten as
\begin{equation}
f(x_{k+1}) \leq f(x^0) - \sum_{j=0}^k C \cos^2(\theta_j) \| g^j \|^2. 
\label{finiteK}
\end{equation}
Since $f$ is bounded below, it follows that $f(x^0)- f(x^{k+1}) < \infty$ for all $k$. Therefore, by taking limit in \eqref{finiteK}, we obtain \eqref{zout}.
\hfill \qed
\end{proof}

If the initial point has no collision, $f_N(x^k)$ is bounded below, and $f_N(x)$ is continuously twice differentiable. Lemma~\ref{gradfNdescent} shows that $d^k$ is a descent direction. Theorem~\ref{localLipschitzFS} proves that $f_N(x)$ is locally Lipschitz continuous. Therefore, all conditions of Theorem \ref{Zoutendijk} hold for $f_N(x)$, which leads to the following claim.
\begin{theorem}
For the discrete logarithmic energy function $f_N$, if the initial point $x^0$ has no collision and $\{ x^k \}$ is generated by Algorithm~\ref{newAlgo}, then the inequality of \eqref{zout} holds.
\label{zoufN}
\end{theorem}

\begin{remark}
Under an assumption that $f$ is geodesically convex, a modificatioin of Zoutendijk theorem on Riemannian is provided in \cite{hga15}. But this assumption is not required in Theorem~ \ref{Zoutendijk}.
\end{remark}

To prove the global convergence of Algorithm~\ref{newAlgo}, we need to show that $\cos(\theta_k)$ is bounded below and away from zero. We divide the proof into a few lemmas.

\begin{lemma}
Given RRBFGS update formula \eqref{E1R}, its inverse update formula is given by
\begin{equation}
E^{k+1} = \tilde{E}^k-\frac{ \tilde{E}^k s^k s^{k^T} \tilde{E}^k}{ s^{k^T} \tilde{E}^k s^{k}} + \frac{ z^k z^{k^T}}{ z^{k^T}s^k}.
\label{EBFGS}
\end{equation}
\end{lemma}
\begin{proof}
Denote $\rho=1/(z^{k^T}s^{k})$, $H= (\tilde{E}^k)^{-1}$, $q= -\rho H z^{k}$, $r=\rho^2 z^{k^T} H z^{k} + \rho$, and $H_+=(E^{k+1})^{-1}$. Expanding the product of \eqref{E1R} gives
\begin{eqnarray}
H_+& = & \left( I-\rho s^{k} z^{k^{T}} \right) H \left( I-\rho z^{k} s^{k^{T}} \right) 	+\rho {s^{k^{T}} s^{k}} \nonumber  \\
& = & H -\rho s^{k} z^{k^T} H - \rho H  z^{k} s^{k^{T}} + \rho^2 s^{k}  ( z^{k^T} H  z^{k}) s^{k^{T}} + \rho s^{k} s^{k^{T}} \nonumber  \\
& = & H + s^k q^T + q s^{k^{T}} + r s^{k}} {s^{k^{T}}.
\label{H1R}
\end{eqnarray}  
We verify \eqref{EBFGS} by showing that $H_+ E^{k+1}=I$. Define $b=s^{k^{T}} \tilde{E}^k s^{k}$ and $a= s^{k^{T}} z^{k}$, therefore $\rho = 1/a$. Then formula \eqref{EBFGS} can be rewritten as
\begin{eqnarray}
E^{k+1} & = & \tilde{E}^k - \frac{\tilde{E}^k s^{k} s^{k^{T}} \tilde{E}^k}{b } + \rho z^{k} z^{k^T} 
\end{eqnarray}
Multiplying on the left by $s^{k^T}$ on both sides yields
\begin{eqnarray}
s^{k^T}   E^{k+1} & = & s^{k^T} \tilde{E}^k -  \frac{s^{k^T} \tilde{E}^k s^{k} s^{k^{T}} \tilde{E}^k}{b } +s^{k^T}  \rho z^{k} z^{k^T}  \nonumber \\
 & = & s^{k^T}  \tilde{E}^k - s^{k^T} \tilde{E}^k +  \rho (s^{k^T}  z^{k}) z^{k^T}  \nonumber \\
 & = &  z^{k^T}.  \nonumber 
\end{eqnarray}
Multiplying on the right by $E^{k+1}$ to \eqref{H1R} and substituting $s^{k^T}   E^{k+1} =z^{k^T}$ yield
\begin{eqnarray}
H_+E^{k+1}& = & \left( I-\rho s^{k} z^{k^{T}} \right) H \left( I-\rho z^{k} s^{k^{T}} \right) E^{k+1} + \rho s^{k^{T}} s^{k}E^{k+1} \nonumber  \\
& = & \left( I-\rho s^{k} z^{k^{T}} \right) H \left( E^{k+1} - \rho z^{k}  z^{k^{T}} \right) + \rho s^{k^{T}} z^{k^T}  \nonumber  \\
& = & \left( I-\rho s^{k} z^{k^{T}} \right) \left[ H  (\tilde{E}^k - \frac{\tilde{E}^k s^{k} s^{k^{T}} \tilde{E}^k}{b } + \rho z^{k} z^{k^T} ) -  \rho H z^{k}  z^{k^{T}} \right] + \rho s^{k^{T}} z^{k^T}  \nonumber  \\
& = &  \left( I-\rho s^{k} z^{k^{T}} \right) \left[ I -  \frac{ s^{k} s^{k^{T}} \tilde{E}^k}{b }  \right] + \rho s^{k^{T}} z^{k^T}  \nonumber  \\
& = &  I  -  \frac{ s^{k} s^{k^{T}} \tilde{E}^k}{b } +\rho s^{k} z^{k^{T}} \frac{ s^{k} s^{k^{T}} \tilde{E}^k}{b }  \nonumber  \\
& = &  I  \nonumber 
\label{H2R}
\end{eqnarray} 
This proves the lemma.
\hfill \qed
\end{proof}

The following lemma is taken from \cite{harville97}
\begin{lemma}
Let $I_m$ and $I_n$ be m- and n-dimensional identity matrices, $A \in \R^{m \times n}$, and $B \in \R^{n \times m}$. Then, $\det(I_m + A B) = \det(I_n + BA)$. In particular, if $m=1$, $x^T \in R^{1 \times n}$, and $y \in \R^{n \times 1}$, then $(1+x^T y ) = \det(I_n + y x^T)$.
\label{rank1det}
\end{lemma}

\begin{lemma}
For $p, q, u, v \in \R^{n}$, the following identity $$\det(I_n + p q^T + u v^T) = (1+q^T p)(1+v^Tu)-(v^T p)(q^T u)$$ holds.
\label{rank2det}
\end{lemma}
\begin{proof}
Let $A = [p, u]$ and $B=[q, v]$, this gives $AB^T = p q^T+ u v^T$. Applying Lemma~\ref{rank1det} yields 
\begin{equation}
\det(I_n+ AB^T)=\det(I_2+B^T A)=\det \left[ \begin{array}{cc} 1+q^Tp & q^T u \\ v^T p & 1+v^T u \end{array} \right] =(1+q^Tp)(1+v^Tu)-(q^Tu)(v^Tp).
\nonumber
\end{equation}
This proves the lemma. 
\hfill \qed
\end{proof}

\begin{lemma}
For inverse RRBFGS update (\ref{EBFGS}), the following relation holds.
\begin{equation}
\det(E^{k+1})= \det(\tilde{E}^k) \frac{ s^{k^T}z^k}{ s^{k^T} \tilde{E}^k s^{k}}.
\label{detE}
\end{equation}
\label{invBFGS}
\end{lemma}
\begin{proof}
In view of Lemmas \ref{zksk} and \ref{succE}, $s^{k^T}z^k>0$ and $E^{k+1} \succ 0$, therefore, $s^{k^T} \tilde{E}^k s^{k} > 0$. Since $\tilde{E}^k=\tilde{E}^{k^T}$ and it is invertiable, Taking determinants of \eqref{EBFGS} gives 
\begin{eqnarray}
\det(E^{k+1}) &=& \det(\tilde{E}^k) \det \left (I-\frac{ s^k s^{k^T} \tilde{E}^k}{ s^{k^T} \tilde{E}^k s^{k}} + \frac{(\tilde{E}^k)^{-1} z^k z^{k^T}}{ z^{k^T}s^k} \right)
\label{EBFGS1}
\end{eqnarray}
Denote $p=-s^k$, $u=(\tilde{E}^k) ^{-1} z^k$, $q^T=s^{k^T} \tilde{E}^k/(s^{k^T} \tilde{E}^k s^{k})$, and $v^T=z^{k^T}/(z^{k^T}s^k)$. Applying Lemma~\ref{rank2det} to the last determinant of \eqref{EBFGS1} yields
\begin{eqnarray}
&& \det \left (I-\frac{ s^k s^{k^T} \tilde{E}^k}{ s^{k^T} \tilde{E}^k s^{k}} + \frac{(\tilde{E}^k)^{-1} z^k z^{k^T}}{ z^{k^T}s^k} \right) \nonumber \\
& = & \left( 1-\frac{s^{k^T} \tilde{E}^k s^{k}}{s^{k^T} \tilde{E}^k s^{k}} \right) \left( 1+\frac{z^{k^T}(\tilde{E}^k)^{-1} z^k}{z^{k^T}s^k} \right)+ \frac{s^{k^T} \tilde{E}^k (\tilde{E}^k)^{-1} z^k}{s^{k^T} \tilde{E}^k s^{k}} \frac{z^{k^T}s^k}{z^{k^T}s^k}  \nonumber \\
& = & \frac{s^{k^T} z^k}{s^{k^T} \tilde{E}^k s^{k}}.
\label{detE1}
\end{eqnarray}
Substituting \eqref{detE1} into \eqref{EBFGS1} yields \eqref{detE}. 
\hfill \qed
\end{proof}

\begin{lemma}
Let $f(t)=t-\log(t) -1$. Then the inequality $t-\log(t) \geq 1$ holds. 
\label{simpleLemma}
\end{lemma}
\begin{proof}
Since $f'(t) = \frac{t-1}{t}$, $f(t)$ is decreasing on $(0,1)$ and increasing on $(1,\infty)$, so it attains its global minimum at $t=1$. Given that $f(1)=0$, we have $f(t) \geq 0$ on $(0,\infty)$, and therefore $t - \log(t) \geq 1$.
\hfill \qed
\end{proof}

\begin{lemma}
Define a function of a positive definite matrix $E$ as
\begin{eqnarray}
\phi(E) = \trace(E) - \log(\det(E)), \nonumber
\end{eqnarray}
where $\log(\cdot)$ denotes the natural logarithm. Then $\phi(E)=n>0$.
\label{phiE}
\end{lemma}
\begin{proof}
Since $E$ is positive definite, all its eigenvalues $(\lambda_1, \ldots, \lambda_n)$ are strictly positive. Since $\trace(E)=\sum_{i=1}^n \lambda_i$ and $\det(E)=\prod_{i=1}^n \lambda_i$, it follows that 
\[ \trace(E) - \log(\det(E))=\sum_{i=1}^n (\lambda_i - \log(\lambda_i)). \]
It follows from Lemma \ref{simpleLemma} that $\phi(E) =\trace(E) - \log(\det(E)) \geq \sum_{i=1}^n 1 =n >0$.
\hfill \qed
\end{proof}

\begin{theorem}
Let $s^k$ and $z^k$ be generated by Algorithm \ref{newAlgo} which meet the inequalities of \eqref{conditions}, i.e.,
\begin{equation}
m \leq \frac{z^{k^T}s^k}{s^{k^T}s^k} \hspace{0.1in} \mbox{and}  \hspace{0.1in}  \frac{z^{k^T}z^k}{z^{k^T}s^k} \leq M.  \nonumber
\label{zConditions}
\end{equation}
Then, there exists a subsequence of indices $\{ j_k \}$ such that
\begin{equation}
\cos(\theta_{j_k} ) \geq \delta > 0. \nonumber
\end{equation}
Furthermore, $x^k \rightarrow \bar{x}$ and $\lim f_N(x^k) = f_N(\bar{x})$.
\label{NorWright}
\end{theorem}
\begin{proof}
Let $m_k$ and $M_k$ be defined as follows:
\begin{equation}
m_k=\frac{z^{k^T}s^k}{s^{k^T}s^k} \geq m, \hspace{0.1in} M_k=\frac{z^{k^T}z^k}{z^{k^T}s^k} \leq M. 
\label{mkMk}
\end{equation}
Recall \eqref{EBFGS}
\begin{equation}
E^{k+1} = \tilde{E}^k-\frac{ \tilde{E}^k s^k s^{k^T} \tilde{E}^k}{ s^{k^T} \tilde{E}^k s^{k}} + \frac{ z^k z^{k^T}}{ z^{k^T}s^k} \nonumber
\end{equation}
where $\tilde{E}^k =P_{x^k \rightarrow  x^{k+1}} {E}^k P_{x^{k+1} \rightarrow x^k}=P_{x^{k+1} \rightarrow x^k}^{-1} {E}^k P_{x^{k+1} \rightarrow x^k}$, we have, $\trace(\tilde{E}^k)=\trace(E^k)$. This leads to
\begin{equation}
\trace(E^{k+1})=\trace(E^k) - \frac{\|  \tilde{E}^k s^k \|^2}{s^{k^T} \tilde{E}^k s^{k}} + \frac{ \| z^k \|^2}{z^{k^T}s^k}.
\label{traceE}
\end{equation}
Using \eqref{tE1R}, \eqref{skR},  and \eqref{calMBFGSR}, we have 
\begin{eqnarray}
\tilde{E}^k s^k &=& P_{x^k \rightarrow  x^{k+1}} {E}^k P_{x^{k+1} \rightarrow x^k} P_{x^k \rightarrow  x^{k+1}} (\alpha d^k) \nonumber \\
&=& \alpha P_{x^k \rightarrow  x^{k+1}} {E}^k d^k  \nonumber \\
&=& -\alpha P_{x^k \rightarrow  x^{k+1}} \grad f(x^k).
\label{Eksk}
\end{eqnarray}
Using the isometry of the parallel transport yields
\begin{eqnarray}
\| \tilde{E}^k s^k \|^2 &=& \alpha^2 \| P_{x^k \rightarrow  x^{k+1}} \grad f(x^k) \|^2 =  \alpha^2 \|  \grad f(x^k) \|^2. \nonumber
\end{eqnarray}
Combining \eqref{Eksk} and \eqref{skR} yields
\begin{eqnarray}
s^{k^T} \tilde{E}^k s^k &=&  -\alpha [P_{x^k \rightarrow  x^{k+1}} (\alpha d^k)]^T P_{x^k \rightarrow  x^{k+1}} \grad f(x^k) = -\alpha^2 d^{k^T}  \grad f(x^k), \nonumber
\end{eqnarray}
hence
\begin{eqnarray}
\cos(\theta_k) = -\frac{\alpha^2 d^{k^T}  \grad f(x^k)}{\alpha^2 \| \grad f(x^k) \| \| d^k \|} =\frac{s^{k^T} \tilde{E}^k s^k}{\| \tilde{E}^k s^k \| \| s^k \|}. \nonumber
\end{eqnarray}
Let $r_k= \frac{s^{k^T} \tilde{E}^k s^k}{\| s^k \|^2}$, we obtain
\begin{eqnarray}
\frac{\| \tilde{E}^k s^k \|^2}{s^{k^T} \tilde{E}^k s^k} = \frac{\| \tilde{E}^k s^k \|^2 \| s^{k} \|^2}{(s^{k^T} \tilde{E}^k s^k)^2} \frac{s^{k^T} \tilde{E}^k s^k}{\| s^k \|^2}=\frac{r_k}{\cos^2(\theta_k)}.
\label{2ndTerm}
\end{eqnarray}
In addition, we have from Lemma~\ref{invBFGS} that
\begin{eqnarray}
\det(E^{k+1})=\det(\tilde{E}^k) \frac{z^{k^T} s^k}{s^{k^T} s^k} \frac{ s^{k^T}s^k}{ s^{k^T} \tilde{E}^k s^{k}} =\det(\tilde{E}^k) \frac{ m_k}{ r_k}. \nonumber
\end{eqnarray}
Let $\phi(E^k) = \trace(E^k) - \log(\det(E^k))$ be defined as in Lemma~\ref{phiE}, using \eqref{traceE}, \eqref{mkMk}, \eqref{2ndTerm}, we have
\begin{eqnarray}
0 & < & \phi(E^{k+1}) = \trace(E^{k+1}) -  \log(\det(E^{k+1}))   \nonumber \\
 & = & \trace(E^{k})-\frac{r_k}{\cos^2(\theta_k)} + M_k -\log(\det(E^{k})) - \log(m_k) + \log(r_k)    \nonumber \\
 & = &  \phi(E^{k}) + (M_k- \log(m_k)-1) + \left[ 1-\frac{r_k}{\cos^2(\theta_k)}  + \log \frac{r_k}{\cos^2(\theta_k)} \right]+ \log \cos^2(\theta_k)
\label{phiC}
\end{eqnarray}
Invoking Lemma \ref{simpleLemma}, the term inside the square brackets is nonpositive. The term inside the parentheses is a constant $C$ and we can assume it is positive. Therefore, the inquality can be rewritten as
\begin{equation}
0< \phi(E^{k+1}) \leq   \phi(E^{1}) + Ck + \sum_{j=1}^k \log \cos^2 (\theta_j).
\label{localC}
\end{equation}
Assume by contradiction that $\cos (\theta_j) \rightarrow 0$. Then, there exist a $k_1>0$ such that for all $j>k_1$, we have $\log \cos^2(\theta_j)< -2C$. Therefore, inequality (\ref{localC}) can be rewritten as 
\begin{eqnarray}
0 & <  & \phi(E^{k+1}) \leq  \phi(E^{1}) + Ck  + \sum_{j=1}^{k_1} \log \cos^2 (\theta_j) + \sum_{j=k_1 + 1}^{k} (-2C)    \nonumber \\
& = & \phi(E^{1})  + \sum_{j=1}^{k_1} \log \cos^2 (\theta_j) + 2Ck_1 -Ck.    \nonumber
\end{eqnarray}
However, the right-hand-side is negative for a large $k$, which is a contradition. Therefore, there is a subsequence of indices $\{ j_k \}$ such that $\cos(\theta_{j_k}) \geq \delta>0$. By Theorem \ref{Zoutendijk}, this implies that $\lim \inf \| \grad f_N(x) \| \rightarrow 0$. Invoking \eqref{skR}, \eqref{calMBFGSR}, and \eqref{gradf}, using the fact that the parallel transport is isometry and Theorem \ref{corLocal}, we have, for $k$ sufficiently large and $\alpha_k \leq 1$
\begin{eqnarray}
\| s^k \| & = & \| x^{k+1} - x^k \| = \| P_{x^k \rightarrow  x^{k+1}} (\alpha_k d^k) \| \nonumber \\
& = & \| (\alpha_k d^k) \|  \leq \| d^k \| = \| (E^k)^{-1} \grad f_N(x^k) \| \leq \|  \grad f_N(x^k) \| /m.    \nonumber
\end{eqnarray}
The last inequality holds because $f_N(x)$ is locally geodesically convex and Lipschitz continuous. Therefore $\lim \inf \| \grad f_N(x) \| \rightarrow 0$ implies $\lim \inf \|  s^k \|  \rightarrow 0$. Again, since $f_N(x)$ is locally strictly geodesically convex, all critical points on $(\S^2)^N$ are isolated. Therefore, $\lim \inf \|  s^k \|  \rightarrow 0$ implies $x^k   \rightarrow \bar{x}$. This complete the proof.
\hfill \qed
\end{proof}

\begin{remark}
By Lemma 4.2, choosing $\gamma_k$ as in (\ref{gamma}) ensures that the conditions in (\ref{zConditions}) of Theorem~\ref{NorWright} hold. In fact, all assumptions—such as local geodesic convexity and local geodesic Lipschitz continuity—are satisfied when applied to $f_N(x)$.
\end{remark}

\subsection{Superlinear convergence rate}\label{superlinear}

To prove the superlinearly convergent rate for Algorithm \ref{newAlgo}, however, we need the following assumption.
\begin{equation}
\sum_{k=0}^{\infty} \| x^k - P_{ \bar{x} \rightarrow x^{k} }\bar{x} \| < \infty
\label{assumption}
\end{equation}
where $\bar{x}$ is a critical point satisying $\grad f(\bar{x}) =0$. The proof for superlinear convergence rate relies on a Taylor expansion of the gradient on Riemannian manifolds \cite[p.~283]{boumal23}.

\begin{theorem}(Taylor expansion of the gradient)
Let $f:\M \rightarrow \R$ be twice continuously differentiable on a manifold $\M$. Let $c(t)$ be any geodesic of $\M$ passing $x$ with $c(0)=x$ and $\dot{c}(0)=h$, and $P_{c(0) \rightarrow c(t)}$ be the parallel transport from $c(0)$ to $c(t)$. Then, the following relation holds.
\begin{eqnarray}
\grad f(c(t)) &=& P_{c(0) \rightarrow c(t)} \grad f(x)+ \int_0^t  P_{c(t) \rightarrow c(\tau)}^{-1} \Hess f(c(\tau)) P_{c(t) \rightarrow c(\tau)} [s] d \tau \nonumber \\
 &=& P_{c(0) \rightarrow c(t)}  \grad f(x)+ \bar{H} s.
\label{diffg}
\end{eqnarray}
where $\bar{H} = \int_0^t  P_{c(t) \rightarrow c(\tau)}^{-1} \Hess f(c(\tau)) P_{c(t) \rightarrow c(\tau)}  d \tau$.
\label{taylor}
\end{theorem}

Using this theorem, we can derive the locally superlinear convergence result.

\begin{theorem}
Consider $f_N(x)$ defined in \eqref{smale7P}. Let $\{ x^k \}$, $\{ s^k \}$, and $\{ y^k \}$ be the sequences generated by Algorithm~\ref{newAlgo}.  Let $\bar{H}$ be definded as in Theorem~\ref{taylor}. Then $\bar{H}$ is strictly positive definite. Moreover the following conditions hold.
\begin{equation}
\frac{y^{k^{\T}}s^k}{s^{k^{\T}}s^k}  \ge m, \hspace{0.1in} \frac{y^{k^{\T}}y^k}{y^{k^{\T}}s^k}  \le M.
\nonumber 
\end{equation}
\label{finite}
\end{theorem}
\begin{proof}
For sufficiently large $k$ and sufficiently small $\delta>0$, the globally convergence guarantees that the iterate $x^k$ will enter the ball of $\dist(x, \bar{x}) \leq \delta$.  Invoking Theorem~\ref{corLocal}, for any point $x$ near $\bar{x}$ satisfying $\dist(x, \bar{x}) \leq \delta$ and $v \in \mathcal{T}_x((\S^2)^N)$, the following inequalities
\begin{equation}
m \| v \|^2 \leq v^T \bar{H}^k v \leq M \| v \|^2  \nonumber 
\end{equation}
hold. Therefore, 
\begin{equation}
\frac{y^{k^T} s^k}{s^{k^T} s^k} = \frac{ s^{k^T} \bar{H}^k  s^k}{s^{k^T} s^k} =\frac{ s^{k^T} } {\| s^k \|} \bar{H}^k \frac{ s^{k^T} } {\| s^k \|} \geq m,  \nonumber 
\end{equation}
and 
\begin{equation}
\frac{y^{k^T} y^k}{y^{k^T} s^k} = \frac{ s^{k^T} (\bar{H}^k)^2  s^k}{s^{k^T} \bar{H}^k s^k} =\frac{ (\bar{H}^k)^{1/2} s^{k^T} } {\| (\bar{H}^k)^{1/2} s^{k} \|} \bar{H}^k \frac{(\bar{H}^k)^{1/2} s^{k} } {\| (\bar{H}^k)^{1/2} s^{k} \|} \leq M.  \nonumber 
\end{equation}
When $k$ is sufficiently large, iterates satisfy these conditions, Algorithm~\ref{newAlgo} Step \ref{selectGamma} sets $\gamma_k=0$. Therefore, the robust Riemannian BFGS reduces to the standard BFGS manifold when $k$ is sufficiently large. 
\hfill \qed
\end{proof}

For convex problem, the superlinear convergence rate of the standard Riemannian BFGS is established in~\cite{rw12}. For nonconvex problem, the superlinear convergence rate of the cautious Riemannian BFGS is established in~\cite{hag18}. Their proofs rely on several assumptions. We mimic the proof of~\cite{noc99} to establish the superlinear convergence rate of RRBFGS for $f_N$ with only one assumption given as in~\eqref{assumption}. In the remainder of this section, let $P_{x^{k+1} \rightarrow \bar{x}}$ be the parallel transportation along a geodesic connecting $x^{k+1}$ to $\bar{x}$, $H_*=P_{ \bar{x} \rightarrow x^{k+1} }\Hess(\bar{x})P_{x^{k+1} \rightarrow \bar{x}}$ denote the Riemannian Hessian of $f_N$ at $\bar{x}$ operated for vectors $v \in \mathcal{T}_{x^{k+1}}((\S^2)^N)$. Since $f_N(x)$ is locally geodesically convex, $H_*^{1/2}=P_{ \bar{x} \rightarrow x^{k+1} }(\Hess(\bar{x}))^{1/2}P_{x^{k+1} \rightarrow \bar{x}}$ is positive. Denote $\hat{s}^k=H_*^{1/2} s^k$, $\hat{y}^k=H_*^{-1/2} y^k$, $\hat{z}^k=H_*^{-1/2} z^k$, $\hat{\tilde{E}}^k=H_*^{-1/2} {\tilde{E}}^k H_*^{-1/2}$, and $\hat{E}^{k+1}=H_*^{-1/2}{E}^{k+1}H_*^{-1/2}$. Pre- and post-multiplying the RRBFGS update formula \eqref{EBFGS} by $H_*^{-1/2}$ and grouping terms appropriately yields

\begin{equation}
\hat{E}^{k+1} = \hat{\tilde{E}}^k-\frac{ \hat{\tilde{E}}^k \hat{s}^k \hat{s}^{k^T} \hat{\tilde{E}}^k}{ \hat{s}^{k^T} \hat{\tilde{E}}^k \hat{s}^{k}} + \frac{ \hat{z}^k \hat{z}^{k^T}}{ \hat{z}^{k^T}\hat{s}^k}.
\label{EBFGS2}
\end{equation}
As in the previous subsectioin, we define
\begin{equation}
\hat{M}_k=\frac{\| \hat{z}^k \|^2}{\hat{z}^{k^T} \hat{s}^k}, \hspace{0.1in} \hat{m}_k = \frac{\hat{z}^{k^T} \hat{s}^k}{ \| \hat{s}^k \|^2}, \hspace{0.1in} \cos(\hat{\theta}_k) =\frac{\hat{s}^{k^T} \hat{\tilde{E}}^k \hat{s}^{k}}{\| \hat{s}^k \| \| \hat{\tilde{E}}^k \hat{s}^{k} \| }, \hspace{0.1in}  \hat{r}_k=\frac{\hat{s}^{k^T} \hat{\tilde{E}}^k \hat{s}^{k}}{ \| \hat{s}^k \|^2}.
\label{multiDefine}
\end{equation}
Since \eqref{EBFGS2} has precisely the same form as the RRBFGS formula \eqref{EBFGS}, it follows from the same argument leading to \eqref{phiC} that 
\begin{equation}
0< \phi(\hat{E}^{k+1}) \leq    \phi(\hat{E}^{k}) + (\hat{M}_k- \log(\hat{m}_k)-1) + [1-\frac{\hat{r}_k}{\cos^2(\hat{\theta}_k)}  + \log \frac{\hat{r}_k}{\cos^2(\hat{\theta}_k)} ]+ \log \cos^2(\hat{\theta}_k).
\label{phiC1}
\end{equation}
We consider only $\gamma_k =0$, as for sufficiently large $k$, RRBFGS is reduced the to standard Riemannian BGSF with $z^k=y^k$, $\hat{z}^k = \hat{y}^k$, $\hat{m}_k = \frac{\hat{y}^{k^T} \hat{s}^k}{ \| \hat{s}^k \|^2}$, and $\hat{M}_k=\frac{\| \hat{y}^k \|^2}{\hat{y}^{k^T} \hat{s}^k}$. Since $ \hat{y}^k$ and $\hat{s}^k$ are vectors on the same tangent plane $\mathcal{T}_{x^{k+1}}((\S^2)^N)$, there is no parallel transport involved in the operations between them.

\begin{lemma}
Let $\delta_k=\max \{ \| x^{k+1}- P_{ \bar{x} \rightarrow x^{k+1} } \bar{x}  \|, \| x^k - P_{ \bar{x} \rightarrow x^{k} } \bar{x}  \|  \}$. Then, there exist a constant $C$ such that
\begin{equation}
\frac{ \| \hat{y}^k - \hat{s}^k \| }{ \| \hat{s}^k \| } \leq C \delta_k.  \nonumber 
\end{equation}
\label{tmp2}
\end{lemma}
\begin{proof}
Note that $y^k=\grad f(c(t)) -  P_{c(0) \rightarrow c(t)}  \grad f(x)$. In view of Theorem \ref{taylor}, we have $y^k = \bar{H}^k s^k$. This yields $y^k -H_* s^k = (\bar{H} - H_*) s^k$, thus $ \hat{y}^k- \hat{s}^k = H_*^{-1/2}(  \bar{H}^k - H_*)H_*^{-1/2} \hat{s}^k $. For $f_N(x)$, according to Theorem \ref{localLipschitzFS}, its Riemannian Hassian is locally  Lipschitz continuous. In view of the definition of $\bar{H}$, we have
\begin{equation}
\| \hat{y}^k- \hat{s}^k  \| \leq \| H_*^{-1/2} \|^2 \| \hat{s}^k \| \|  \bar{H}^k - H_* \| \leq \|  H_*^{-1/2} \|^2 \| \hat{s}^k \|  L_3 \delta_k.  \nonumber 
\end{equation}
This shows that
\begin{equation}
\frac{\| \hat{y}^k- \hat{s}^k  \| } { \| \hat{s}^k \| } \leq C \delta_k.
\label{hatyksk}
\end{equation}
where $C= \|  H_*^{-1/2} \|^2 L_3$ is a constant.
\hfill \qed
\end{proof}

This lemma palys an important role in the proof of the superlinear convergence stated below.

\begin{theorem}
Assume that \eqref{assumption} holds. The iterates generated by Algorithm~\ref{newAlgo} for $f_N$ converge to a local minimizer $\bar{x}$ at which the Hassian is locally geodesically Lipschitz continuous. Moreover, $\{ x_k \}$ converges to $\bar{x}$ at a superlinear rate.
\end{theorem} 
\begin{proof}
Since $\| \hat{s}^k +(\hat{y}^k -\hat{s}^k ) \| = \| \hat{y}^k  \| \leq \| \hat{s}^k  \| + \| \hat{y}^k  - \hat{s}^k  \|$ and $ \| \hat{y}^k  - (\hat{y}^k -\hat{s}^k ) \| = \| \hat{s}^k  \| \leq \| \hat{y}^k  \| + \| \hat{y}^k  -\hat{s}^k  \|$ imply $ \| \hat{y}^k  \| - \| \hat{s}^k  \| \leq \| \hat{y}^k  - \hat{s}^k  \|$ and $\| \hat{s}^k  \| - \| \hat{y}^k  \| \leq \|\hat{y}^k  - \hat{s}^k  \|$, applying Lemma~\ref{tmp2} to these inequalities yields 
\begin{equation}
(1-C \delta_k) \| \hat{s}^k \| \leq \| \hat{y}^k \| \leq (1+C \delta_k) \| \hat{s}^k \|.
\label{hatykIneq}
\end{equation}
Squaring \eqref{hatyksk} and using \eqref{hatykIneq} yield
\begin{equation}
(1-C \delta_k)^2 \| \hat{s}^k \|^2 -2  \hat{y}^{ k^T}\hat{s}^k  + \| \hat{s}^k \|^2 \leq   \| \hat{y}^k \|^2 - 2  \hat{y}^{ k^T}\hat{s}^k +  \| \hat{s}^k \|^2 \leq C^2 \delta_k^2 \| \hat{s}^k \|^2, \nonumber
\end{equation}
which in turn yields
\begin{equation}
2  \hat{y}^{ k^T}\hat{s}^k \geq   2 (1- C \delta_k) \| \hat{s}^k \|^2.  \nonumber
\end{equation}
It then follows from the definition of $\hat{m}_k$ that
\begin{equation}
\hat{m}_k = \frac{ \hat{y}^{ k^T}\hat{s}^k}{ \| \hat{s}^k \|^2} \geq    (1- C \delta_k). 
\label{hatmk}
\end{equation}
Combining (\ref{hatykIneq}) and (\ref{hatmk}) gives
\begin{equation}
\hat{M}_k = \frac{ \| \hat{y}^k \|^2 }{ \| \hat{y}^{ k^T}\hat{s}^k \|} \leq  \frac{(1+ C \delta_k)^2 }{  1- C \delta_k}. 
\nonumber  
\end{equation}
Denote $C \delta_k=t$. If $0< t< 1/2$, than $t^2<t$. Consequently, 
\begin{equation}
\hat{M}_k \leq   \frac{(1+t)^2}{1-t} = 1 + \frac{3t + t^2}{1-t} \leq 1+\frac{4t}{1-t} \leq 1+ \frac{4C \delta_k }{  1- C \delta_k} \leq 1+4C \delta_k . 
\label{bigMk}
\end{equation}
According to Lemma \ref{simpleLemma}, $-t/(1-t) - \log(1-t) \leq 0$. If $C \delta_k < 1/2$, then $$\log(1-C \delta_k) \geq \frac{ - C \delta_k}{ 1- C \delta_k} \geq -2 C \delta_k.$$ Applying this relation to \eqref{hatmk} yields
\begin{equation}
\log(\hat{m}_k)  \geq \log(1-C \delta_k) \geq  -2 C \delta_k.
\label{smallmk}
\end{equation}
Substituting (\ref{bigMk}) and (\ref{smallmk}) into (\ref{phiC1}) gives
\[
0< \phi(\hat{E}^{k+1}) \leq  \phi(\hat{E}^{k}) + 6 C \delta_k + \left[1-\frac{\hat{r}_k}{\cos^2(\hat{\theta}_k)}  + \log \frac{\hat{r}_k}{\cos^2(\hat{\theta}_k)} \right]+ \log \cos^2(\hat{\theta}_k).
\]
Summing this expression and making use of (\ref{assumption}) yield
\[
\sum_{j =0}^{\infty} \left( \log \frac{1}{\cos^2(\hat{\theta}_j)} - \left[ 1-\frac{\hat{r}_j}{\cos^2(\hat{\theta}_j)}  + \log \frac{\hat{r}_j}{\cos^2(\hat{\theta}_j)} \right] \right) \leq   \phi(\hat{E}^0) + 6 C \sum_{j =0}^{\infty} \delta_j < \infty.
\]
Since $\log \frac{1}{\cos^2(\hat{\theta}_j)} \geq 0$ and the term in the square brackets is nonpositive for all $j$, we obtain the following two limits
\[
\lim_{j \rightarrow \infty} \log \frac{1}{\cos^2(\hat{\theta}_j)} =0, \hspace{0.1in} \lim_{j \rightarrow \infty} \left[ 1-\frac{\hat{r}_j}{\cos^2(\hat{\theta}_j)}  + \log \frac{\hat{r}_j}{\cos^2(\hat{\theta}_j)} \right] =0,
\]
which implies that
\begin{equation}
\lim_{j \rightarrow \infty} \cos^2(\hat{\theta}_j) =1, \hspace{0.1in} \lim_{j \rightarrow \infty} \hat{r}_j=1.
\label{limits}
\end{equation}
Finally, by making use of (\ref{multiDefine}), we have
\begin{eqnarray}
\frac{\| H_*^{-\frac{1}{2}}(\tilde{E}^k-H_*)s_k \|^2}{\| H_*^{\frac{1}{2}}s_k \|^2} & = & \frac{\| (\hat{\tilde{E}}^k-I) \hat{s}^k \|^2}{\|  \hat{s}^k \|^2} \nonumber \\ & = & \frac{\| \hat{\tilde{E}}^k \hat{s}^k \|^2-2\hat{s}^{k^T}\hat{\tilde{E}}^k \hat{s}^k+\hat{s}^{k^T}\hat{s}^{k}}{\|  \hat{s}^k \|^2}=\frac{\hat{r}_k^2}{\cos^2(\hat{\theta}_k)}-2\hat{r}_k+1.
\end{eqnarray}
By the relation in (\ref{limits}), the right-hand side tends to zero as $k \to \infty$. Consequently,$$\lim_{k \to \infty} \frac{\Vert{} (\tilde{E}^k - H_*) s_k \Vert{}}{\Vert{} s_k \Vert{}^2} = 0.$$ According to \cite[Theorem~3.6]{noc99}, the algorithm converges in superlinear rate.
\hfill \qed
\end{proof}

\section{Computational complexity}
This section discusses the computational complexity of the proposed Algorithm \ref{newAlgo} for a special case of $\gamma_k = 1$. As we indicated, this special case is amount to a steepest descent algorithm on Riemannian manifolds, which is Algorithm~\ref{armijoRiemann} with $d=-\grad f_N(x)$. First we show that the pullback of ${f}_N(\hat{x})=f_N(\Exp_x(t v))$ has Lipschitz continuous gradient.

\begin{lemma}
Let $\M_0=(\S^2)^N \setminus \Delta$, where $\Delta=\{ x \in (\S^2)^N~:~ x_i = x_j \mbox{ for some } i \neq j\}$. Let $x^0,x^1 \ldots, $ be generated by Algorithm~\ref{armijoRiemann} with $d=-\grad f_N(x)$ and contained in a compact subset $K \subset \M_0$, the pullback ${f}_N(\hat{x})$ has Lipschitz continuous gradient with constant $L$, that is, for all $x \in \{ x^0,x^1 \ldots,  \}$ and for all $v \in  \mathcal{T}_x((\S^2)^N)$, it holds that
\[
| {f}_N(\hat{x})- [f(x) + \langle  v, \grad f(x) \rangle ] | \leq \frac{L}{2} \| v \|^2.
\]
\label{pullback0}
\end{lemma}
\begin{proof}
Let $c(t)=(c_1(t), \ldots, c_N(t)) = \Exp_x(tv)$ be the geodesic on $(\S^2)^N$, where each componenet $c_i(t)$ is a geodesic on $\S^2$ starting at $x_i$ with velocity $v_i$. Denote ${f}_N(\hat{x})=f_N(c(t)): =\phi(t)$, where $t \in [0,1]$ and $f_N \in C^{\infty}(\M_0)$. Therefore, $\phi(0)=f_N(x)$, $\phi'(t) = \langle \dot{c}(t), \grad f_N(c(t)) \rangle$, and $\phi'(0) = \langle v, \grad f_N(x) \rangle$. Differentiating $\phi'(t)$ once more using metric compatibility of the Levi-Civita connection $\nabla$ and the geodesic equation $\nabla_{\dot{c}(t)}\dot{c}(t) = 0$ gives
\[
\phi''(t) = \bigl\langle \nabla_{\dot{c}(t)}\dot{c}(t), \operatorname{grad} f_N(c(t)) \bigr\rangle_{c(t)} + \bigl\langle \dot{c}(t), \nabla_{\dot{c}(t)} \operatorname{grad} f_N(c(t)) \bigr\rangle_{c(t)} = \operatorname{Hess} f_N(c(t))\bigl[\dot{c}(t), \dot{c}(t)\bigr],
\]
where $\operatorname{Hess} f_N(p)[w, w] = \langle \nabla_w \operatorname{grad} f_N(p), w \rangle_p$ is the Riemannian Hessian of $f_N$ at $p$.  By the second-order Taylor expansion of $\phi$ around $t = 0$ evaluated at $t = 1$:
\[
\phi(1) = \phi(0) + \phi'(0) + \int_0^1 (1 - t)\,\phi''(t)\,\mathrm{d}t.
\]
Rearranging and using $\phi(1) = {f}_N(\hat{x})$, $\phi(0) = f_N(x)$, and $\phi'(0) = \langle v, \operatorname{grad} f_N(x) \rangle_x$:
\begin{equation}
{f}_N(\hat{x}) - \bigl(f_N(x) + \langle v, \operatorname{grad} f_N(x) \rangle_x\bigr) = \int_0^1 (1 - t)\,\operatorname{Hess} f_N(c(t))\bigl[\dot{c}(t), \dot{c}(t)\bigr]\,\mathrm{d}t.
\label{pullback}
\end{equation}
Since $c(t)$ is a constant-speed geodesic, $\Vert{}\dot{c}(t)\Vert{}  = \Vert{}\dot{c}(0)\Vert{} = \Vert{}v\Vert{}$ for all $t \in [0, 1]$. Therefore, for any $t \in [0, 1]$:
\begin{equation}
\bigl\vert{}\operatorname{Hess} f_N(c(t))\bigl[\dot{c}(t), \dot{c}(t)\bigr]\bigr\vert{} \le \bigl\Vert{}\operatorname{Hess} f_N(c(t))\bigr\Vert{} \Vert{}\dot{c}(t)\Vert{}^2 = \bigl\Vert{}\operatorname{Hess} f_N(c(t))\bigr\Vert{}\Vert{}v\Vert{}^2.
\label{hessIneq}
\end{equation}
Since each pairwise term $g_{ij}(x) = -\frac{1}{2}\log\Vert{}x_i - x_j\Vert{}^2$ is smooth on the compact set $K$ (since $\Vert{}x_i - x_j\Vert{} \ge \delta > 0$ on $K$). On $\S^2$ with the induced metric, the orthogonal projection onto $T_p (\S^2)$ is $P_p = I_3 - p p^\top$, and the Levi-Civita covariant derivative of a smooth vector field $X$ along $w \in T_p (\S^2)$ is $\nabla_w X = P_p(\mathrm{D}_w \tilde{X})$ for any smooth extension $\tilde{X}$ to $\mathbb{R}^3$. Because $K$ is compact and each $g_{ij}$ has bounded Euclidean and Riemannian first and second derivatives on $K$, the operator norm $\bigl\Vert{}\operatorname{Hess} f_N(p)\bigr\Vert{}$ is bounded on $K$:
\[
L := \sup_{p \in K} \bigl\Vert{}\operatorname{Hess} f_N(p)\bigr\Vert{} < \infty.
\]
Substituting the bound on $\phi''(t)$ into the remainder integral:
\begin{equation}
\begin{aligned} \bigl\vert{} {f}_N(\hat{x}) - \bigl(f_N(x) + \langle v, \operatorname{grad} f_N(x) \rangle_x\bigr)\bigr\vert{} &\le \int_0^1 (1 - t)\,\bigl\vert{}\phi''(t)\bigr\vert{}\,\mathrm{d}t \\ &\le \left(\int_0^1 (1 - t)\,\mathrm{d}t\right) L\,\Vert{}v\Vert{}^2 \\ &= \frac{L}{2}\Vert{}v\Vert{}^2. \end{aligned}
\label{pullbackG}
\end{equation}
This completes the proof.
\hfill \qed 
\end{proof}
Under three assumptions list below:
\begin{itemize}
\item[A1:] For any critical point $\bar{x}$, $f(\bar{x}) > -\infty$
\item[A2:] There exists $C=\min\{ \alpha_k \}$ such that for all $k \geq 0$, $f(x^{k+1})-f(x^k) \leq C \sigma_1 \| \grad f(x^k) \|^2$
\item[A3:] The pullback ${f}_N(\hat{x})=f_N(\Exp_x(t v))$ has Lipschitz continuous gradient satisfying \eqref{pullbackG}
\end{itemize}
Boumal et al. \cite{bac19} provided an iteration bound as follows: 
\begin{theorem}[Boumal et al. \cite{bac19}]
Under A1, A2, and A3, Algorithm \ref{armijoRiemann} with $d=-\grad f_N(x)$ returns a point $\hat{x} \in \M_0$ satisfying $f_N(\hat{x}) < f_N(x^0)$ and $\| \grad f_N(\hat{x}) \| \leq \epsilon$ in at most
\[
\left\lceil \frac{f_N(x^0)-f_N(\bar{x})}{\min \{1, \frac{1-\sigma_1}{L} \}} \frac{1}{\epsilon^2}  \right\rceil
\]
iterations.
\label{steepestD}
\end{theorem}

It has been shown in Lemma \ref{Wolfe} that A1 holds for $f_N(\bar{x})$, and A2 holds because Wolfe condition~\eqref{C1} holds for $f_N(x)$. That A3 holds for $f_N(x)$ is proved in Lemma~\ref{pullback0}. Therefore, we have
\begin{theorem}
Algorithm \ref{armijoRiemann} with $d=-\grad f_N(x)$ returns a point $\hat{x} \in \M_0$ satisfying $f_N(\hat{x}) < f_N(x^0)$ and $\| \grad f_N(\hat{x}) \| \leq \epsilon$ in at most
\[
\left\lceil \frac{f_N(x^0)-f_N(\bar{x})}{\min \{1, \frac{1-\sigma_1}{L} \}} \frac{1}{\epsilon^2}  \right\rceil
\]
iterations. Algorithm \ref{armijoRiemann} with $d=-\grad f_N(x)$ returns a point $\hat{x} \in \M_0$ satisfying $f_N(\hat{x}) < f_N(x^0)$ and $f_{N}(\hat{x}) - f_{N}({x}^{*}) \le c\log N$ in at most
\[
\left\lceil \frac{f_N(x^0)-f_N(\bar{x})}{\min \{1, \frac{1-\sigma_1}{L} \}} \frac{1+ \frac{L}{2}}{c \log N}  \right\rceil
\]
iterations.
\label{steepestFn}
\end{theorem}
\begin{proof}
The first part directly follows from Theorem \ref{steepestD}. Following the derivation of \eqref{pullback}, \eqref{hessIneq}, and \eqref{pullbackG}, let $v= -\grad f_N(\hat{x})$ be the steepest descent direction, for $\Vert{}\operatorname{grad} f_N(\hat{x})\Vert{}^2 \leq \epsilon$, we have
\begin{equation}
\begin{aligned}  \bigl\vert{} f_N(\bar{x}) - {f}_N(\hat{x}) \bigr\vert{} & \leq  \bigl\vert{} \langle v, \operatorname{grad} f_N(\hat{x}) \rangle_x \bigr\vert{} + \int_0^1 (1 - t)\,\bigl\vert{}\phi''(t)\bigr\vert{}\,\mathrm{d}t \\ &\leq  \| \operatorname{grad} f_N(\hat{x}) \|^2 + \left(\int_0^1 (1 - t)\,\mathrm{d}t\right) L\,\Vert{}v\Vert{}^2 \\ & =   \left( 1 +  \frac{L}{2} \right) \Vert{}\operatorname{grad} f_N(\hat{x})\Vert{}^2 \leq  \left( 1 +  \frac{L}{2} \right) \epsilon^2 = c \log N. \end{aligned}
\label{pullbackHat}
\end{equation}
For $\Vert{}\operatorname{grad} f_N(\hat{x})\Vert{} \leq \epsilon$, we need at most $\left\lceil \frac{f_N(x^0)-f_N(\bar{x})}{\min \{1, \frac{1-\sigma_1}{L} \}} \frac{1}{\epsilon^2}  \right\rceil$ iterations; if $\epsilon = \sqrt{\frac{c \log N}{\left( 1 +  \frac{L}{2} \right)}}$, the last equality of (\ref{pullbackHat}) holds, i.e., $\bigl\vert{} f_N(\bar{x}) - {f}_N(\hat{x}) \bigr\vert{} \leq c \log N$. Therefore, we need at most $\left\lceil \frac{f_N(x^0)-f_N(\bar{x})}{\min \{1, \frac{1-\sigma_1}{L} \}} \frac{1+ \frac{L}{2}}{c \log N}  \right\rceil$ iterations to find a $\hat{x}$ such that $\bigl\vert{} f_N(\bar{x}) - {f}_N(\hat{x}) \bigr\vert{} \leq c \log N$. 
\hfill \qed
\end{proof}

\section{Conclusions}
This paper proposes a robust Riemannian BFGS algorithm for minimizing the discrete logarithimic energy function, which is related to Smale's $7$-th problem. It is proved that the algorithm is globally convergent to a local minimizer. Moreover, it has superlinear convergence rate if the accumulative error between the iterates and the local minimizer is finite. When the algorithm reduces to the steepest descent algorithm, we provide an iterative complexity bound for the algorithm to find a local minimizer.
Finally, the algorithm can be adapted to solve the general twice differentiable objective functions defined on general Riemannian manifolds but that is beyond the scope of this paper.

\section{AI declaration}
AI (OpenAI GPT-6) is used in the proofs given in the Appendix. The AI derivations however have been examined by the author who remains solely responsible for
all mathematical claims, proofs, references, and conclusions.

\begin{appendices}

\section{Proof of locally Lipschitz continuous for the Hessian of $f_N$}
\begin{proof}
Let $s=x_i^T x_j$, where $(x_i,x_j) \in \S^2 \times \S^2$. Since $\| x_i \| =1 = \| x_j \|$ and $\| x_i - x_j \| \geq C_0$, it follows that 
\begin{equation}
1-s=1 -x_i^T x_j = \frac{1}{2} \| x_i - x_j \|^2 \geq \frac{C_0^2}{8}. \nonumber
\end{equation}
Denote $g(s)= -\frac{1}{2} \log (2(1-s))=-\frac{1}{2} \log(\| x_i - x_j \|^2)=f_N(x)$, we have 
\begin{equation}
g'(s)= \frac{1}{2(1-s)}, \hspace{0.1in} g''(s)=\frac{1}{2(1-s)^{2}}, \hspace{0.1in}  g'''(s)=\frac{1}{(1-s)^{3}}. \nonumber
\label{gDer}
\end{equation}
and
\begin{equation}
| g'(s) | \leq \frac{4}{C_0^2}, \hspace{0.1in} | g''(s)| =\frac{32}{C_0^4}, \hspace{0.1in}  | g'''(s) |=\frac{512}{ C_0^6}.
\label{gabs}
\end{equation}
At a pair of point $(x_i,x_j)$, for the tangent vector $X=(u,v) \in \mathcal{T}_{(x_i,x_j)}(\S^2 \times \S^2)$, the derivative of $s=x_i^Tx_j$ in Euclidean space is $(x_j,x_i)$. Applying projection $P_i=I-x_ix_i^T$ and $P_j=I-x_jx_j^T$ to $(x_j,x_i)$, since $u \perp x_i$, $v \perp x_j$, the derivative of $s=x_i^Tx_j$ on $\S^2$ along $X=(u,v)$ is given by
\begin{equation}
Ds[X] = \langle (x_j-(x_i^Tx_j)x_i, x_i-(x_i^Tx_j)x_j), (u, v) \rangle= \langle (A,B), (u, v) \rangle =u^T x_j+x_i^T v \nonumber
\label{dsX}
\end{equation}
where $A=x_j-(x_i^Tx_j)x_i$, $B=x_i-(x_i^Tx_j)x_j$, and $ \langle (A,B), (u, v) \rangle $ represent inner product of $(A,B)$ and $(u, v)$. Let $Y=(a,b) \in  \mathcal{T}_{(x_i,x_j)}(\S^2 \times \S^2)$, and $Z=(w,z) \in  \mathcal{T}_{(x_i,x_j)}(\S^2 \times \S^2)$, similarly
\begin{eqnarray}
Ds[Y]=a^T x_j+x_i^T b, \hspace{0.1in} Ds[Z]=w^T x_j+x_i^T z. \nonumber
\label{dsY}
\end{eqnarray}
Denote $\otimes$ as a covector that maps a vector to a scalar. Therefore 
\begin{subequations}
\begin{equation}
(Ds \otimes Ds)[X,Y]=(u^T x_j+x_i^T v)(a^T x_j+x_i^T b), \nonumber
\end{equation}
\begin{equation}
(Ds \otimes Ds \otimes Ds)[X,Y,Z]=(u^T x_j+x_i^T v)(a^T x_j+x_i^T b)(w^T x_j+x_i^T z). \nonumber
\end{equation}
 \nonumber   
\end{subequations}
Let $\phi(i,j) := \phi(x_i,x_j)=g\circ s(x_i,x_j)$. For a one-variable function $g$ and the scalar function $s$, the first derivative is 
\begin{equation}
\nabla \phi(i,j)=g'(s) \nabla s. \nonumber
\end{equation}
The second derivative is 
\begin{equation}
\nabla^2 \phi(i,j)=g''(s) D s[X] \otimes Ds[Y] + g'(s) \nabla^2 s[X,Y]. \nonumber
\end{equation}
The third derivative is 
\begin{eqnarray}
\nabla^3 \phi(i,j)& = & g'''(s) D s[X] \otimes Ds[Y] \otimes Ds[Z]  \nonumber \\
& + &  g''(s) (\nabla^2 s[X,Z] \otimes Ds[Y] + Ds[X] \otimes \nabla^2 s[Y,Z] +  Ds[Z] \otimes \nabla^2 s[X,Y])  \nonumber \\
& + &    g'(s) \nabla^3 s[X,Y,Z].
\label{thirdD}
\end{eqnarray}

Let $x=(x_1, \ldots, x_n)$ and $y=(y_1, \ldots, y_n) \in (\S^2)^N$, $c(t)=(c_1(t), \ldots, c_N(t))$ be the geodesic from $x$ to $y$. Take arbitrary $u,v \in \mathcal{T}_x ((\S^2)^N)$, and define $u(t) = P_tu$, $v(t)=P_tv$ are parallel transport along $c(t)$. Since parallel transport is an isometry, $\| u(t) \| = \| u\|$ and $\| v(t) \| = \| v \|$. Denote $h(t) = \Hess f_N(c(t))(u(t),v(t))$, then
\begin{eqnarray}
h'(t) & = & (\nabla_{\dot{c}(t)} \Hess f_N)(u(t), v(t))  \nonumber \\
 & = & \nabla^3  f_N(c(t))(\dot{c}(t), u(t), v(t)).  \nonumber 
\label{hd}
\end{eqnarray}
Since $\dot{c}(t) =  \dist(x,y)$, 
\begin{eqnarray}
| h'(t) | & \leq & \| \nabla^3  f_N(c(t)) \| \| \dot{c}(t) \|  \| u(t) \| \| v(t) \|.  \nonumber \\
 & \leq & \sum_{i<j} \|  \nabla^3   \phi(i,j)  \| \| \dot{c}(t) \|  \| u  \| \| v \| .
\label{hde}
\end{eqnarray}
Assume that $\sum_{i<j} \|  \nabla^3   \phi(i,j) \| \leq K$ is bounded, integrating (\ref{hde}) over $t \in [0,1]$ gives
\begin{eqnarray}
| h(1) - h(0) | & = & | P_{y \rightarrow x} \Hess f_N(y) P_{x \rightarrow y } - \Hess f_N(x) |   \| u  \| \| v \|  \nonumber \\
 & = & K \dist(x,y) \| u  \| \| v \| ,
 \nonumber 
\end{eqnarray}
which is the definition of the local Lipschitz continuous for $f_N(x)$.

Now we show that $\sum_{i<j} \|  \nabla^3   \phi(i,j) \| \leq K$ is indeed bounded. First, we estimate the magnitude of $\nabla^3 \phi(i,j)$. In view of~(\ref{dsX}),  since $\| x_i \|=\| x_j \| =1$. it follows that
\begin{equation}
Ds[X] = u^T x_j+x_i^T v \leq \| u \| + \| v \| \leq \sqrt{2} \| X \|. 
\label{dsX1}
\end{equation}
Similarly,
\begin{subequations}
\begin{equation}
Ds[Y] = a^T x_j+x_i^T b \leq \| a \| + \| b \| \leq \sqrt{2} \| Y \|, 
\label{dsY1}
\end{equation}
\begin{equation}
Ds[Z] = w^T x_j+x_i^T z \leq \| w \| + \| z \| \leq \sqrt{2} \| Z \|.
\label{dsZ1}
\end{equation}
\end{subequations}
In view of (\ref{dsX}), since $u \perp x_i$ and $v \perp x_j$, it follows that
\begin{align}
\nabla_{x} A[u,v]=v-[D_x(x_i \cdot x_j)] x_i - (x_i \cdot x_j)  D_x x_i = v -(x_j \cdot u + x_i \cdot v)x_i - x_i^Tx_j u.
\end{align}
\begin{align}
D_{x} A[u,v]=(I-x_i x_i^T)[ v -(x_j \cdot u + x_i \cdot v)x_i - x_i^Tx_j u]=v-x_i^Tv x_i - x_i^T x_j u.
\end{align}
Similarly
\begin{align}
\nabla_{x} B[u,v]=u-[D_x(x_i \cdot x_j)] x_j - (x_i \cdot x_j)  D_x x_j = u -(x_j \cdot u + x_i \cdot v)x_j - x_i^Tx_j v.
\end{align}
\begin{align}
D_{x} B[u,v]=(I-x_j x_j^T)[ u -(x_j \cdot u + x_i \cdot v)x_j - x_i^Tx_j v]=u-x_j^Tu x_j - x_i^T x_j v.
\end{align}
Therefore, 
\begin{equation}
\nabla^2 s[X]= (D_{x} A[u,v], D_{x} B[u,v]) = (v-x_i^Tv x_i - x_i^T x_j u, u-x_j^Tu x_j - x_i^T x_j v).
\end{equation}
For $Y=(a,b) \in \mathcal{T}_{x_i,x_j}(\S^2 \times \S^2)$, since $a \perp x_i$, $b \perp x_j$, and $x_i^T x_j\leq 1$, it follows that
\begin{eqnarray}
\nabla^2 s[X,Y] & = & [(v-x_i^Tv x_i - x_i^T x_j u]^Ta +[ u-x_j^Tu x_j - x_i^T x_j v]^T b \nonumber \\
&=& v^Ta -  x_i^T x_j (u^T a +v^T b) +b^T u \nonumber \\
& \leq & \| v \| \| a \| + \| u \| \| a \| + \| v \| \| b \| + \| b \| \| u \| \leq 4 \| X \| \| Y \|.
\label{secD}
\end{eqnarray}
Similarly, we have
\begin{equation}
\nabla^2 s[X,Z] \leq 4 \| X \| \| Z \|, \hspace{0.1in} \nabla^2 s[Y,Z] \leq 4 \| Y \| \| Z \|.
\label{secD1}
\end{equation}
For $X=(u,v), Y=(a,b), Z=(w,z) \in \mathcal{T}_{x_i,x_j}(\S^2 \times \S^2)$, $u,a,w \in \mathcal{T}_{x_i} \S^2$, $v,b,z \in \mathcal{T}_{x_j} \S^2$, since  $u,a,w \perp x_i$, $v,b,z \perp x_j$, and since parallel transport preserves the vector length, $\| X \|^2 = \| u \|^2 + \| v \|^2$, $\| Y \|^2 = \| a \|^2 + \| b \|^2$, $\| Z \|^2 = \| w \|^2 + \| z \|^2$, it follows that
\begin{eqnarray}
\nabla^3 s[X,Y,Z] & = & (\nabla_{Z} \nabla s)(X,Y)
\end{eqnarray}
Choose local vector fields $X(t)$ and $Y(t)$ along a curve $(x_i(t), x_j(t))$ with $(x_i(0), x_j(0))=Z=(w,z)$ such that $X(t)$ $Y(t)$  are parallel along the curve. Thus, $\nabla_Z X=0$ and $\nabla_Z Y=0$. This implies that $\nabla_w u=0$, $\nabla_z v=0$, $\nabla_w a=0$, and $\nabla_z b=0$. For the unit sphere, the relation between Euclidean and Riemannian derivative is
\begin{subequations}
\begin{equation}
D_w u= \nabla_w u - (u \cdot w) x_i =  - (u \cdot w) x_i,
\end{equation}
\begin{equation}
D_w a= \nabla_w a - (a \cdot w) x_i =  - (a \cdot w) x_i,
\end{equation}
\begin{equation}
D_z v= \nabla_z v - (v \cdot z) x_j =  - (v \cdot z) x_j,
\end{equation}
\begin{equation}
D_z b= \nabla_z b - (b \cdot z) x_j =  - (b \cdot z) x_j.
\end{equation}
\label{groupD}
\end{subequations}
In view of (\ref{secD}), $\nabla^2 s[X,Y] =  v^Ta -  x_i^T x_j (u^T a +v^T b) +b^T u$, it follows that
\begin{equation}
\nabla^3 s[X,Y,Z] = D_Z(v^Ta)  + D_Z(b^T u)- [D_z(x_i^T x_j)] (u^T a +v^T b)-(x_i^T x_j)[ D_Z(u^T a +v^T b)].
\label{thirdDs}
\end{equation}
For each item in (\ref{thirdDs}), using \eqref{groupD}, we have 
\begin{eqnarray}
D_Z(u^Tb) & = & (D_w u )b+ u (D_z b) \nonumber \\
 & = & (- (u \cdot w) x_i ) \cdot b+ u (- (b \cdot z) \cdot  x_j)  \nonumber \\
 & = & -(u^T w)(x_i^T b) - (b^T z)(u^Tx_j )
\label{thirdD1}
\end{eqnarray}
Similarly, we have
\begin{eqnarray}
D_Z(v^Ta) & = & -(a^T w)(x_i^T v) - (v^T z)(a^Tx_j),
\label{thirdD2}
\end{eqnarray}
\begin{eqnarray}
D_Z(x_i \cdot x_j) & = & (x_j^T w  + x_i^Tz) \leq \| w \| + \| z \| = \sqrt{2} \| Z \|
\label{thirdD3}
\end{eqnarray}
\begin{eqnarray}
D_Z(u \cdot a) & = & [D_w u ] \cdot a + u \cdot  [D_w a] = 0
\label{thirdD4}
\end{eqnarray}
\begin{eqnarray}
D_Z(v \cdot b) & = & [D_z v ] \cdot b + v \cdot  [D_z b] = 0
\label{thirdD5}
\end{eqnarray}
Consequently, 
\begin{eqnarray}
D_Z(u \cdot a + v \cdot b)  = 0
\label{thirdD6}
\end{eqnarray}
Substituting (\ref{thirdD1})-(\ref{thirdD5}) into (\ref{thirdDs}) yields
\begin{eqnarray}
\nabla^3 s[X,Y,Z] & = & -(a^T w)(x_i^T v) - (v^T z)(a^Tx_j)  -(u^T w)(x_i^T b) - (b^T z)(u^Tx_j ) \nonumber \\
& & - (x_j^T w + x_i^Tz) (u^T a +v^T b).
\nonumber  
\end{eqnarray}
Since
\begin{subequations}
\begin{equation}
| -(a^T w)(x_i^T v) | \leq \| a \| \| w \| \| x_i \| \| v \| \leq \| X \| \| Y \| \| Z \|, \nonumber 
\end{equation}
\begin{equation}
| - (v^T z)(a^Tx_j) | \leq \| a \| \| z \| \| x_j \| \| v \| \leq \| X \| \| Y \| \| Z \|, \nonumber 
\end{equation}
\begin{equation}
| -(u^T w)(x_i^T b)| \leq \| b \| \| w \| \| x_i \| \| u \| \leq \| X \| \| Y \| \| Z \|, \nonumber 
\end{equation}
\begin{equation}
| - (b^T z)(u^Tx_j ) | \leq \| b \| \| z \| \| x_j \| \| u \| \leq \| X \| \| Y \| \| Z \|, \nonumber 
\end{equation}
\begin{equation}
|  - (x_j^T w + x_i^Tz) (u^T a +v^T b) | \leq (\| w \| + \| z \|)( | X^T Y|) \leq \sqrt{2} \| X \| \| Y \| \| Z \|, \nonumber 
\end{equation}
 \nonumber \end{subequations}
it follows that 
\begin{equation}
| \nabla^3 s[X,Y,Z]| \leq (4 + \sqrt{2})  \| X \| \| Y \| \| Z \|. \nonumber 
\label{thirdDall}
\end{equation}
Substituting (\ref{gabs}), (\ref{dsX1}), (\ref{dsY1}), (\ref{dsZ1}), (\ref{secD}), (\ref{secD1}), and (\ref{thirdDall}) into (\ref{thirdD}) yields the conclusion that $|\nabla^3 \phi(i,j)| \leq C$ and $C$ depends on $C_0$.

Finally, 
\begin{eqnarray}
\| \nabla^3  f_N(c(t)) \| & \leq & \sum_{i<j} \|  \nabla^3   \phi(i,j) \| \leq \frac{N(N-1)}{2} C , \nonumber 
\end{eqnarray}
the last inequality follows from the fact that there are $\frac{N(N-1)}{2}$ items in the summation. Denoting $K=\frac{N(N-1)}{2} C$ shows that the assumption made below (\ref{hde}) is true. This proves the claim.
\hfill \qed
\end{proof}

\end{appendices}


\end{document}